\PassOptionsToPackage{hyperfootnotes=false}{hyperref}
\documentclass[a4paper,fleqn]{cas-sc}
\let\small\normalsize

\usepackage[authoryear,longnamesfirst]{natbib}
\usepackage{amsthm}
\usepackage{mathtools}
\usepackage{enumitem}
\usepackage{needspace}
\hypersetup{colorlinks=true,citecolor=blue,urlcolor=blue,linkcolor=blue}

\numberwithin{equation}{section}
\theoremstyle{plain}
\newtheorem{theorem}{Theorem}
\newtheorem{lemma}{Lemma}
\newtheorem{corollary}{Corollary}
\theoremstyle{definition}
\newtheorem{example}{Example}
\newtheorem{remark}{Remark}
\newcommand{\E}{\mathbb E}
\newcommand{\PP}{\mathbb P}
\newcommand{\R}{\mathbb R}
\newcommand{\C}{\mathbb C}
\newcommand{\N}{\mathcal N}
\newcommand{\dd}{\,\mathrm d}
\newcommand{\chisq}[1]{\chi^2(#1,\N)}

\begin{document}
\shorttitle{Normal approximation in $\chi^2$ distance}
\shortauthors{C. Lai et al.}

\title[mode=title,size={\fontsize{14}{17}\selectfont}]{Normal approximation in \texorpdfstring{$\chi^2$}{\unichar{967}\unichar{178}} distance for sums of conditionally independent random variables}

\author{Chenyijie Lai}
\ead{lcyj20040725@mail.dlut.edu.cn}

\author{Song-Hao Liu}
\ead{liusonghao@dlut.edu.cn}

\author{Dawei Lu}
\cormark[1]
\ead{ludawei_dlut@163.com}

\affiliation{
    organization={School of Mathematical Sciences, Dalian University of Technology},
    city={Dalian},
    state={Liaoning},
    country={China}}

\cortext[1]{Corresponding author}

\begin{abstract}
We study normal approximation in $\chi^2$ distance for standardized
sums of independent and conditionally independent random variables,
and derive two complementary results, both applicable to conditional
independence. On the one hand, for independent random variables with
laws in a fixed finite family, we give necessary and sufficient
conditions for Hermite expansions of $\chi^2$ distance at each fixed
order in the central limit theorem. Furthermore, we extend this characterization
to conditional independence given a finite partition. On the other hand, we derive sufficient conditions for expansions
to any fixed order under conditional independence, without requiring
the laws to belong to a fixed finite family or the conditioning
$\sigma$-algebra to be generated by a finite partition. 
\end{abstract}


\ExplSyntaxOn
\cs_set:Npn \__first_footerline: { { \small\sffamily \__short_authors: } }
\bool_gset_true:N \g_stm_nologo_bool
\box_if_exist:NT \g_stm_key_box { \box_set_wd:Nn \g_stm_key_box { 0pt } }
\ExplSyntaxOff
\maketitle
\hypersetup{pdfauthor={Chenyijie Lai, Song-Hao Liu and Dawei Lu},pdfsubject={Probability theory}}

\section{Introduction}\label{S1}
Let $X_1,X_2,\ldots$ be independent real random variables with
\begin{equation}\label{1.1}
\mathbb E X_j=0,\qquad\mathbb E X_j^2=1,\qquad
S_n=\frac1{\sqrt n}\sum_{j=1}^nX_j.
\end{equation}
We approximate $S_n$ by $\mathcal N=N(0,1)$, using a distance-like quantity called  $\chi^2$ distance.
Write $\varphi(x)=(2\pi)^{-1/2}e^{-x^2/2}$. For $Y$ with density $p_Y$, the $\chi^2$ distance between $Y$ and $\mathcal N$ is defined as   
\begin{equation}\label{1.2}
\chi^2(Y,\mathcal N)
 =\int_{\mathbb R}\left(\frac{p_Y(x)}{\varphi(x)}-1\right)^2
       \varphi(x)dx,
\end{equation}
with value $+\infty$ if $Y$ has no density. We consider $\chi^2$ distance partly because convergence in this
distance implies convergence in total variation and relative
entropy \citep{vEH2014}.

The $\chi^2$ distance has its roots in Pearson's classical goodness of fit statistic \citep{Pearson1900} and belongs to the general class of $f$ divergences studied by \citet{AliSilvey1966} and \citet{Csiszar1967}.
Convergence in $\chi^2$ distance is stronger than weak convergence and may fail even when the classical central limit theorem applies.
Its validity therefore requires additional conditions and merits separate investigation.
The study of normal approximation in $\chi^2$ distance dates back to the 1980s. Under certain conditions, \citet{Fomin1982} established an $O(n^{-1})$ convergence rate for $\chi^2(S_n,\mathcal N)$.  \citet{DM2017} also studied convergence rates, though the convergence conditions they imposed are relatively restrictive.

For independent copies of $X_1$, \citet{BCG2019} proved
\begin{equation}\label{1.3}
\chi^2(S_n,\mathcal N)\to0
\quad\Longleftrightarrow\quad
\begin{cases}
\text{(i)} & \chi^2(S_m,\mathcal N)<\infty
\quad\text{for some }m\ge1,\\
\text{(ii)} & \mathbb E e^{tX_1}<e^{t^2}
\quad\text{for every }t\ne0.
\end{cases}
\end{equation}
Under these conditions, for every integer $s\ge3$,
\begin{equation}\label{1.4}
\chi^2(S_n,\mathcal N)
 =\sum_{k=1}^{s-2}\frac{c_k}{n^k}+O(n^{-s+1}).
\end{equation}
Here $c_1=(\mathbb E X_1^3)^2/6$; if $\mathbb E X_1^3=0$, then
$c_1=0$ and $c_2=(\mathbb E X_1^4-3)^2/24$. To illustrate the boundary case of Condition~\eqref{1.3}(ii), they constructed examples satisfying \eqref{1.3}(i) and $\mathbb E e^{tX_1}\le e^{t^2}$, but convergence in $\chi^2(S_n,\mathcal N)$ fails. This shows that, in the i.i.d. setting, nonzero equality points of \eqref{1.3}(ii) prevent convergence. 

The characterization in \eqref{1.3} raises the question of whether a similar necessary and sufficient criterion can be established for general independent random variables. Applying \eqref{1.3} to every marginal does not answer
the question. In Example~\ref{E4}, each marginal has finite $\chi^2$ distance, and satisfies
$\mathbb E e^{tX_j}<e^{t^2}$ for every $t\neq0$. Nevertheless, in this case the sequence $\{\chi^2(S_n,\mathcal N)\}_{n\ge1}$ 
has a strictly positive lower limit. 

The above discussion leads us to consider two complementary directions. The first is to seek such a characterization within a more restricted class of distributions. For a sequence of independent random variables with distributions drawn from a fixed finite family, Theorem~\ref{T1} gives necessary and sufficient conditions for Hermite expansions of
$\chi^2(S_n,\mathcal N)$ at each fixed order. If the sequence is i.i.d., Theorem~\ref{T1} recovers the results \eqref{1.3} and \eqref{1.4}  of \citet{BCG2019}. Theorem~\ref{T2} extends this characterization to conditional independence given a finite partition. If the random variable sequence is independent, Theorem~\ref{T2} reduces to Theorem~\ref{T1}.

The second direction is to seek sufficient conditions without requiring necessity, as in the work of \citet{Zach2026}. For independent summands, he
used the average marginal distance
\begin{equation}\label{1.5}
	\delta_n=\frac1n\sum_{j=1}^n\chi^2(X_j,\mathcal N).
\end{equation}
For $n\ge2$, he proved that
\begin{align}
	\delta_n\le0.82&\ \Longrightarrow\
	\chi^2(S_n,\mathcal N)\le\frac{\delta_n+C\delta_n^2}{n-1},
	\label{1.6}\\
	\delta_n\le1.69&\ \Longrightarrow\
	\chi^2(S_n,\mathcal N)\le\frac{\delta_n+C_1\delta_n^2}{n^2-1}
	\quad\text{if all }X_j\text{ are symmetric}.
	\label{1.7}
\end{align}
Here $C$ and $C_1$ are absolute constants. For independent summands, Theorem~\ref{T3} gives an asymptotic expansion of $\chi^2(S_n,\mathcal N)$ to any fixed order under strictly weaker conditions than those in \eqref{1.6} and \eqref{1.7}. Furthermore, the same conclusion holds for conditionally independent summands.

Our proofs employ methods from the classical Bargmann–Fock space; see \citet{Folland1989} and \citet{Zhu2012Fock}
for background. By the Fock norm identity, the remainder in each finite Hermite
expansion of $\chi^2$ distance equals the squared Fock norm of
the corresponding Taylor remainder of the normalized moment
generating function.

The remainder of this paper is organized as follows. Section~\ref{S2} presents the main results,
Section~\ref{S3} gives the examples, and
proofs of the main theorems are given in Section~\ref{S4}. Additional proofs and further consequences are given in the \hyperref[SS]{Supplementary Material}.

\section{Main results}\label{S2}
Let $H_k$ denote the Hermite polynomials, defined by
\begin{equation}\label{2.1}
e^{xz-z^2/2}=\sum_{k=0}^{\infty}H_k(x)\frac{z^k}{k!}.
\end{equation}
We begin with an extension of the i.i.d. results
\eqref{1.3} and
\eqref{1.4} of \citet{BCG2019}
to independent random variables whose laws belong to
a fixed finite family. Let $Y_1,\ldots,Y_r$ be random variables with the distinct laws
in this family, and let $N_a(n)$
be the number of variables of type $a$ among the
first $n$ terms. For the theorem below, we consider the following conditions.
\begin{align}
	&\sup_{t\in\mathbb R}e^{-t^2}\mathbb E e^{tY_a}<\infty
	\quad(1\le a\le r),\label{2.2}\\
	&\chi^2(S_m,\mathcal N)<\infty
	\quad\text{for some fixed integer }m\ge1,\label{2.3}\\
	&\frac{N_a(n)}n\longrightarrow\pi_a>0,
	\qquad\sum_{a=1}^r\pi_a=1.\label{2.4}
\end{align}
\begin{theorem}\label{T1}
Suppose \eqref{1.1} and
\eqref{2.2}--\eqref{2.4} hold. Then the nonzero real solutions of
\begin{equation}\label{2.5}
\lim_{n\to\infty}\prod_{j=1}^n
       (\mathbb E e^{tX_j})^{1/n}=e^{t^2},\qquad t\ne0,
\end{equation}
form a finite set. Thus we may choose $\delta>0$ such that
all these solutions satisfy $|t|>\delta$. (If there are no nonzero solutions to \eqref{2.5},
any fixed $\delta>0$ is admissible.)

Furthermore, for every fixed integer $q\ge1$,
\begin{equation}\label{2.6}
\chi^2(S_n,\mathcal N)
 =\sum_{k=3}^{3q}\frac{\bigl(\mathbb E H_k(S_n)\bigr)^2}{k!}
       +O(n^{-q-1})
\end{equation}
if and only if
\begin{equation}\label{2.7}
\int_{|t|>\delta}
 \left(\frac{\prod_{j=1}^n\mathbb E e^{tX_j}}{e^{nt^2}}\right)^2dt
       =O\bigl(n^{-q-\frac32}\bigr).
\end{equation}
\end{theorem}

\begin{remark}\label{R1}
In the i.i.d. setting, condition~\eqref{1.3}(i)
implies \eqref{2.2} and
coincides with \eqref{2.3}, while \eqref{2.4} holds automatically.
Thus the assumptions \eqref{2.2}--\eqref{2.4} impose no
additional restrictions in the i.i.d. case covered by
\eqref{1.3}.
\end{remark}
\begin{remark}\label{R2}
Under the assumptions of Theorem~\ref{T1}, for each fixed
integer $q\ge1$, \eqref{2.6} is equivalent to
\begin{equation}\label{2.8}
 \chi^2(S_n,\mathcal N)
 =\sum_{k=1}^{q}\frac{c_{k,n}}{n^k}+O\!\left(\dfrac{1}{n^{q+1}}\right).
\end{equation}
Here
$c_{1,n}=\frac1{6n^2}(\sum_{j=1}^n\mathbb EX_j^3)^2$.
If $\sum_{j=1}^n\mathbb EX_j^3=0$, then $c_{1,n}=0$ and
$c_{2,n}=\frac1{24n^2}(\sum_{j=1}^n(\mathbb EX_j^4-3))^2$.
Moreover, for every fixed integer $k\ge1$, $c_{k,n}\to c_k$ as
$n\to\infty$, where $c_k$ depends only on the cumulants of the fixed
types $Y_1,\ldots,Y_r$ up to order $3k$ and their limiting frequencies
$\pi_1,\ldots,\pi_r$.

\end{remark}

In contrast to the i.i.d. case, where $\mathbb E e^{t_0X_1}=e^{t_0^2}$ for some $t_0\ne0$
prevents convergence, Theorem~\ref{T1} allows convergence even when \eqref {2.5} has nonzero solutions. The following corollary illustrates this distinction.
\begin{corollary}\label{C1}
Under the assumptions of Theorem~\ref{T1}, the following assertions hold.
\begin{enumerate}[label=(\roman*)]
\item If
\begin{equation}\label{2.9}
\lim_{n\to\infty}\prod_{j=1}^n
       \bigl(\mathbb E e^{tX_j}\bigr)^{1/n}<e^{t^2}
       \qquad(t\ne0),
\end{equation}
then \eqref{2.7} holds for every fixed $q\ge1$
(in fact, the left-hand side of \eqref{2.7} decays exponentially).
Consequently,
$\chi^2(S_n,\mathcal N)\to 0$ as $n\to\infty$.

\item If there exists $t\in\mathbb R$ such that
\[
\lim_{n\to\infty}\prod_{j=1}^n
       \bigl(\mathbb E e^{tX_j}\bigr)^{1/n}>e^{t^2},
\]
then \eqref{2.7} fails for every fixed $q\ge1$, and there
are $c>0$ and $n_0$ such that
\begin{equation}\label{2.10}
\chi^2(S_n,\mathcal N)\ge e^{cn}-1\qquad(n\ge n_0).
\end{equation}
\item If
\begin{equation}\label{2.11}
\lim_{n\to\infty}\prod_{j=1}^n
       \bigl(\mathbb E e^{tX_j}\bigr)^{1/n}\le e^{t^2}
       \qquad(t\in\mathbb R)
\end{equation}
and equality holds at some $t\ne0$, then
$\chi^2(S_n,\mathcal N)$ may exhibit different
asymptotic behaviors, even among sequences with
the same limiting product on the left-hand side in \eqref{2.11}.
\end{enumerate}
\end{corollary}

In case~(iii), for the same limiting product, $\chi^2(S_n,\mathcal N)$ can diverge to infinity, remain
bounded above and away from zero, or converge to zero, as Example~\ref{E1} shows.
    
We next give necessary and sufficient conditions for convergence and for achieving any prescribed polynomial rate. Here and below, $a_n\sim b_n$ means that $a_n/b_n\to1$ as $n\to\infty$. For a random variable $Y$ whose moment generating function is finite
in a neighborhood of zero, denote its $k$th cumulant by
\[
\kappa_k(Y)
=\left.\frac{d^k}{dt^k}\log\mathbb E e^{tY}\right|_{t=0},
\qquad k=1,2,\ldots.
\]

\begin{corollary}\label{C2}
Under the assumptions of Theorem~\ref{T1},
\begin{equation}\label{2.12}
\chi^2(S_n,\mathcal N)\longrightarrow0
\quad\Longleftrightarrow\quad
\int_{\mathbb R}
 \left(\frac{\prod_{j=1}^n\mathbb E e^{tX_j}}{e^{nt^2}}\right)^2dt
       \sim\sqrt{\frac\pi n}.
\end{equation}
Moreover, for every fixed $\alpha>0$ and any admissible $\delta$,
\begin{equation}\label{2.13}
\chi^2(S_n,\mathcal N)=O(n^{-\alpha})
\quad\Longleftrightarrow\quad
\begin{cases}
\displaystyle
\int_{|t|>\delta}
 \left(\frac{\prod_{j=1}^n\mathbb E e^{tX_j}}{e^{nt^2}}\right)^2dt
       =O(n^{-\alpha-\frac12}),\\[2mm]
\begin{aligned}
&\displaystyle
\sum_{j=1}^n\kappa_k(X_j)
       =O\bigl(n^{(k-\alpha)/2}\bigr).
\end{aligned}
\end{cases}
\end{equation}
The second
condition is required for every integer $k$ satisfying $3\le k<\alpha+2$, it is  empty when $0<\alpha\le1$.
\end{corollary}
The convergence rate of $\chi^2(S_n,\mathcal N)$ to zero need not
be an integer power of $n^{-1}$, as illustrated by Example~\ref{E1}.

If the independent sequence is, in a suitable sense, close to identically distributed, Theorem~\ref{T1} reduces to a natural extension of \eqref{1.3} and \eqref{1.4}.
\begin{corollary}\label{C3}
Suppose \eqref{1.1} and \eqref{2.2}--\eqref{2.4} hold, and
\[
 \sup_{1\le a\le r,\ n\ge1}|N_a(n)-n\pi_a|<\infty.
\]
Then
\begin{equation}\label{2.14}
 \chi^2(S_n,\mathcal N)\longrightarrow0
 \quad\Longleftrightarrow\quad
 \prod_{a=1}^r(\mathbb Ee^{tY_a})^{\pi_a}<e^{t^2}
 \quad(t\ne0).
\end{equation}
Furthermore, under the assumptions of this corollary,
either condition in \eqref{2.14} implies
\eqref{2.6} for every fixed $q\ge1$.
\end{corollary}

Next, we extend Theorem~\ref{T1} to a certain conditionally independent setting. 

\begin{theorem}\label{T2}
Let $A_1,\ldots,A_d$ be a finite partition
with $\mathbb P(A_\ell)>0$ for $1\le\ell\le d$.
Suppose that, conditional on each $A_\ell$,
$(X_j)_{j\ge1}$ is independent, has laws in a fixed finite family,
and satisfies the conditional versions of \eqref{1.1}
and \eqref{2.2}--\eqref{2.4}.
Then, for each $1\le\ell\le d$, the nonzero real
solutions of
\begin{equation}\label{2.15}
\lim_{n\to\infty}\prod_{j=1}^n
\bigl(\mathbb E(e^{tX_j}\mid A_\ell)\bigr)^{1/n}
=e^{t^2},\qquad t\ne0,
\end{equation}
form a finite set. Since the partition is finite, we may choose $\delta>0$ such that, for every $1\le\ell\le d$, 
all these solutions satisfy $|t|>\delta$. (If there are no nonzero solutions for any
$1\le\ell\le d$, any fixed $\delta>0$ is admissible.)

Furthermore, for every fixed integer $q\ge1$,
\begin{equation}\label{2.16}
\chi^2(S_n,\mathcal N)
 =\sum_{k=3}^{3q}\frac{\bigl(\mathbb E H_k(S_n)\bigr)^2}{k!}
       +O(n^{-q-1})
\end{equation}
if and only if
\begin{equation}\label{2.17}
\int_{|t|>\delta}
 \left(\frac{\mathbb E e^{t\sum_{j=1}^nX_j}}{e^{nt^2}}\right)^2dt
       =O\bigl(n^{-q-\frac32}\bigr).
\end{equation}
\end{theorem}
\begin{remark}\label{R3}
	Under the assumptions of Theorem~\ref{T2},
	fix an admissible $\delta>0$. For each fixed integer $q\ge1$,
	\eqref{2.17} is equivalent to
	\[
	\int_{|t|>\delta}
	\left(
	\frac{\prod_{j=1}^n \mathbb E(e^{tX_j}\mid A_\ell)}{e^{nt^2}}
	\right)^2 dt
	=O(n^{-q-3/2})
	\qquad \text{for every }\ell=1,\ldots,d.
	\]
\end{remark}
The corresponding corollaries  
are given in the \hyperref[SS.3]{Supplementary Material}. In
Example~\ref{E3}, we check the conditions of Theorem~\ref{T2} for a class of dependent random variables. 

Theorem~\ref{T3} removes the assumptions on finite family and allows arbitrary partitions. 

\begin{theorem}\label{T3}
Let $0\le a<\sqrt{15}/4$, $n\ge2$, and let
$X_1,\ldots,X_n$ be conditionally independent
given a $\sigma$-algebra $\mathcal E$, with
\[
 \mathbb E(X_j\mid\mathcal E)=0,\qquad
 \mathbb E(X_j^2\mid\mathcal E)=1
 \quad(1\le j\le n)\qquad\text{almost surely}.
\]
Suppose that
\begin{equation}\label{2.18}
 \frac1n\sum_{j=1}^n
 \sqrt{\chi^2\!\left(\mathcal L(X_j\mid\mathcal E),\mathcal N\right)}
 \le a\qquad\text{almost surely},
\end{equation}
then, there are deterministic coefficients
$c_{k,n}$, $k\ge1$, such that, for every fixed integer $q\ge1$,
\begin{equation}\label{2.19}
 \chi^2(S_n,\mathcal N)=\sum_{k=1}^q\frac{c_{k,n}}{n^k}+O\!\left(\dfrac{1}{n^{q+1}}\right).
\end{equation} 
If $\mathcal L(X_j\mid\mathcal E)$ is symmetric almost
surely for every $1\le j\le n$, the restriction $0\le a<\sqrt{15}/4$ can be relaxed to $0\le a<4/3$.
\end{theorem}
The first coefficient in \eqref{2.19} is
$c_{1,n}=\frac1{6n^2}(\sum_{j=1}^n\mathbb EX_j^3)^2$. It is invariant under the choice of the conditioning $\sigma$-algebra $\mathcal E$, provided the assumptions of Theorem~\ref{T3} remain satisfied. If $\sum_{j=1}^n\mathbb E(X_j^3\mid\mathcal E)=0$ almost surely, then
$c_{1,n}=0$ and
$c_{2,n}=\frac1{24n^2}(\sum_{j=1}^n(\mathbb EX_j^4-3))^2$. For each fixed $k$, $|c_{k,n}|\le C(a,k)$, and an explicit formula for $c_{k,n}$ is given in
Section~\ref{SS.1} of the Supplementary Material.

The trivial $\sigma$-algebra gives the independent case. 
For independent variables, \eqref{2.18} reduces to a bound on
$\Delta_n=\frac1n\sum_{j=1}^n\sqrt{\chi^2(X_j,\mathcal N)}$. It can be seen that $\Delta_n^2\le\delta_n$, and
$0.82<15/16$, $1.69<16/9$. Hence the assumptions in
\eqref{1.6} and \eqref{1.7} imply the assumptions of
Theorem~\ref{T3}.

\section{Examples}\label{S3}
The notation $f_n\asymp g_n$ means that $cg_n\le f_n\le Cg_n$ for all sufficiently large $n$, with constants $0<c\le C<\infty$ independent of $n$.
We write $\lfloor x\rfloor$ for the greatest integer
not exceeding $x$.

The first example illustrates the third case of 
Corollary~\ref{C1}.

\begin{example}\label{E1}
Let $Z$ be standard normal, $\xi$ be independent of $Z$, and 
\[
 \PP(\xi=0)=\frac{99}{100},\qquad
 \PP(\xi=10)=\PP(\xi=-10)=\frac1{200},\qquad
 Y=\frac{Z+\xi}{\sqrt2}.
\]
We construct an independent sequence whose variables have either the
law of $Y$ or the standard normal law. Let $x_*$ be the unique positive solution of $x\sinh x/(99+\cosh x)=2\log((99+\cosh x)/100)$, whose existence and uniqueness are proved in the \hyperref[SS.5]{Supplementary Material}. Let
\begin{equation}\label{3.1}
  t_*=\frac{x_*}{\sqrt{50}},\qquad
  B_0=\log\mathbb E e^{t_*Y}-\frac{t_*^2}{2},\qquad
  \pi_*=\frac{t_*^2}{2B_0}.
\end{equation}
Then $B_0>0$ and $0<\pi_*<1$.

First choose an independent sequence $\{X_j\}_{j\ge1}$ with these two
possible laws. Let $N_Y(n)$ and $N_Z(n)$ count the variables of type
$Y$ and the standard normal variables, respectively, among the first
$n$ terms. Arrange that
\[
  N_Y(n)=\lfloor\pi_*n\rfloor,\qquad
  N_Z(n)=n-N_Y(n)\qquad(n\ge1).
\]
Then the assumptions
\eqref{2.2}--\eqref{2.4} hold, and
\begin{equation}\label{3.2}
\begin{aligned}
  \lim_{n\to\infty}\prod_{j=1}^n
      \bigl(\mathbb E e^{tX_j}\bigr)^{1/n}
  &\le e^{t^2},\qquad t\in\mathbb R.
\end{aligned}
\end{equation}
The only nonzero equality points of \eqref{3.2} are $\pm t_*$.

We now perturb the type counts. For each fixed
$K\in\mathbb R$, choose a new independent sequence with the same two
types, whose counts satisfy, for all sufficiently large $n$,
\begin{equation}\label{3.3}
  N_Y(n)=\lfloor\pi_*n-K\log n\rfloor,\qquad
  N_Z(n)=n-N_Y(n).
\end{equation}
This perturbation leaves the limiting product in \eqref{3.2} and its nonzero equality points unchanged.
For each fixed $0<\delta<t_*$, we have
\begin{equation}\label{3.4}
\begin{aligned}
  \int_{|t|>\delta}
  \left(\frac{\prod_{j=1}^n\mathbb E e^{tX_j}}{e^{nt^2}}\right)^2dt
  \asymp n^{-2KB_0-1/2}.
\end{aligned}
\end{equation}
Therefore, Theorem~\ref{T1} gives, for every fixed integer
$q\ge1$,
\begin{equation}\label{3.5}
\begin{aligned}
  \chi^2(S_n,\mathcal N)
  &=\sum_{k=3}^{3q}\frac{(\mathbb E H_k(S_n))^2}{k!}
       +O(n^{-q-1})
  &\quad\Longleftrightarrow\quad
       K\ge\frac{q+1}{2B_0}.
\end{aligned}
\end{equation}
Combining \eqref{3.4} with
\eqref{4.38} and \eqref{4.39}
gives
\begin{equation}\label{3.6}
  \chi^2(S_n,\mathcal N)\asymp n^{-2}+n^{-2KB_0}.
\end{equation}
Thus the distance diverges for $K<0$, remains bounded above and away
from zero for $K=0$, and converges to zero for $K>0$. For $K>0$, its
order is $n^{-\min\{2,\,2KB_0\}}$. In particular, every rate
$n^{-\alpha}$ with $0<\alpha<2$ occurs.
\end{example}

We next illustrate the scope of Theorem~\ref{T3}
through an independent sequence with $\delta_n\to\infty$
and a dependent sequence that cannot be conditionally
independent given any fixed finite partition.

\begin{example}\label{E2}
For each integer $k\ge1$,
let $r_k\in(0,1)$ satisfy
\[
\frac12\left[(1-r_k^2)^{-1/2}+(1+r_k^2)^{-1/2}\right]-1
=\frac{4^k}{16}.
\]
Such $r_k$ exists and is unique for each fixed $k$.
Let $q_{2^k}$ be the density of
$\tfrac12N(0,1-r_k)+\tfrac12N(0,1+r_k)$, and let $q_j=\varphi$ at all other
indices, where $\varphi$ is the standard normal density. First take
independent variables $X_j$ with densities $q_j$. Then,
 for $n\ge2$, we have 
\begin{equation}\label{3.7}
\begin{aligned}
\Delta_n&=\frac1{4n}\sum_{\substack{k\ge1\\2^k\le n}}2^k<\frac12,
&\delta_n&=\frac1{16n}\sum_{\substack{k\ge1\\2^k\le n}}4^k>\frac n{64}.
\end{aligned}
\end{equation}
 Thus Theorem~\ref{T3}
applies even though $\delta_n$ used by
\citet{Zach2026} diverges. Applying Theorem~\ref{T3} with $q=3$ gives
\[
\chi^2(S_n,\mathcal N)
=\frac{3}{8n^4}
\left(\sum_{2^k\le n}r_k^2\right)^2
+O(n^{-4})
\sim
\frac{3}{8(\log 2)^2}
\frac{(\log n)^2}{n^4}.
\]

For a dependent version, let $U$ be uniform on $[0,1]$. Conditional on
$U=u$, take independent variables $\widetilde X_j$ with densities
\begin{equation}\label{3.8}
p_{j,u}(x)=(1-u)\varphi(x)+u q_j(x),
\qquad 0\le u\le1,
\end{equation}
and put $\widetilde S_n=n^{-1/2}\sum_{j=1}^n\widetilde X_j$.
Then we have
\[
\frac1n\sum_{j=1}^n
\sqrt{\chi^2\bigl(\mathcal L(\widetilde X_j\mid U),\mathcal N\bigr)}
=U\Delta_n<\frac12
\quad\text{almost surely}.
\]
Applying Theorem~\ref{T3} with $\mathcal E=\sigma(U)$ yields
\begin{equation}\label{3.9}
		\chi^2(\widetilde S_n,\mathcal N)
		\sim
		\frac{3}{32(\log2)^2}
		\frac{(\log n)^2}{n^4}.
\end{equation}

For $k\ne\ell$, we have $\operatorname{Cov}(\widetilde X_{2^k}^4,\widetilde X_{2^\ell}^4)
=\frac34r_k^2r_\ell^2>0$. Thus the variables are genuinely dependent. Moreover, this infinite sequence cannot be conditionally independent
given any fixed finite partition, as proved in the \hyperref[SS.5]{Supplementary
Material}. It therefore illustrates the general conditioning allowed in
Theorem~\ref{T3}.
\end{example}

We then use Theorem~\ref{T2}
to compare the effects of cancellation of
unconditional and conditional third moments.

\begin{example}\label{E3}
Set
\[
a=\frac{\sqrt6+\sqrt2}{2},\qquad
b=\frac{\sqrt6-\sqrt2}{2},\qquad
\mathbb P(Y=a)=\frac{b}{a+b},\qquad
\mathbb P(Y=-b)=\frac{a}{a+b}.
\]
Let $\{Y_j\}_{j\ge1}$ be independent copies of $Y$, and 
$\{Z_j\}_{j\ge1}$ be independent standard normal variables.
Fix $0<\theta<1$ and take independent signs $R,T\in\{-1,1\}$ with
\[
\mathbb P(R=1)=\mathbb P(T=-1)=\frac{1+\theta}{2},
\qquad \mathbb ER=\theta,\qquad \mathbb ET=-\theta.
\]
Assume that $R,T,\{Y_j\}_{j\ge1}$ and $\{Z_j\}_{j\ge1}$ are mutually
independent. For $i\in\{0,1,2\}$ and $j\ge1$, define
\begin{equation}\label{3.10}
\begin{gathered}
X_{2j-1}^{(i)}=Z_j,\quad X_{4j-2}^{(i)}=RY_{2j-1},\quad X_{4j}^{(0)}=-TY_{2j},\quad X_{4j}^{(1)}=TY_{2j},
\quad X_{4j}^{(2)}=-RY_{2j},\\
S_n^{(i)}=\frac1{\sqrt n}\sum_{j=1}^nX_j^{(i)},\qquad
m_n=\lfloor n/2\rfloor,\qquad \mathcal E=\sigma(R,T).
\end{gathered}
\end{equation}
For each $i$, the sequence $\{X_j^{(i)}\}_{j\ge1}$ is conditionally
independent given $\mathcal E$ and satisfies the assumptions of
Theorem~\ref{T2}. On each part of the partition,
for every $t\ne0$,
\[
\lim_{n\to\infty}
\left(
\prod_{j=1}^n
\mathbb E[e^{tX_j^{(i)}}\mid\mathcal E]
\right)^{1/n}
\le e^{5t^2/8}<e^{t^2}.
\]
Hence Theorem~\ref{T2} gives the Hermite expansion for every fixed
$q\ge1$. Each sequence is dependent, since $\operatorname{Cov}\bigl((X_2^{(i)})^3,(X_6^{(i)})^3\bigr)
=2(1-\theta^2)>0$.

On the one hand, the two sequences with $i=0,1$ differ only by the sign of $T$ in
\eqref{3.10}. Their third moments satisfy

\[
\sum_{j=1}^n\mathbb E[(X_j^{(1)})^3]=0
\quad(m_n\ \text{even}),
\qquad \sum_{j=1}^n\mathbb E[(X_j^{(0)})^3]
=\sqrt2\theta m_n.
\]
Theorem~\ref{T2} gives
\begin{equation}\label{3.11}
\chi^2(S_n^{(1)},\N)
\sim\frac{5(1-\theta^2)^2}{576n^2}, \qquad 
\chi^2(S_n^{(0)},\N)
=\frac{\theta^2m_n^2}{3n^3}+O(n^{-2})
\sim\frac{\theta^2}{12n}.
\end{equation}

On the other hand, the sequences with $i=1,2$ have the same marginal laws. If $m_n$ is even, then
\[
\sum_{j=1}^n\mathbb E[(X_j^{(1)})^3]
=\sum_{j=1}^n\mathbb E[(X_j^{(2)})^3]=0,
\]
and
\[
\begin{aligned}
\sum_{j=1}^n\mathbb E[(X_j^{(1)})^3\mid\mathcal E]
=\frac{m_n}{\sqrt2}(R+T), \qquad
\sum_{j=1}^n\mathbb E[(X_j^{(2)})^3\mid\mathcal E]
=0\quad\text{almost surely}.
\end{aligned}
\]
Theorem~\ref{T2} gives
\begin{equation}\label{3.12}
\chi^2(S_n^{(2)},\N)
\sim
\begin{cases}
\displaystyle\frac1{5n^4},&m_n\ \text{even},\\[4pt]
\displaystyle\frac{\theta^2}{3n^3},&m_n\ \text{odd}.
\end{cases}
\end{equation}

For every $\sigma$-algebra $\mathcal F$,
\[
\chi^2\bigl(\mathcal L(X_{2j}^{(i)}\mid\mathcal F),\N\bigr)
=\infty\quad\text{almost surely}
\qquad(j\ge1,\ i=0,1,2).
\]
Consequently, none of these sequences satisfies the hypothesis of
Theorem~\ref{T3}.
\end{example}

Finally, we present the counterexample discussed
in the Introduction.

\begin{example}\label{E4}
Let the variables $R_j,Z_j$, $j\ge1$, be mutually independent, with each
$R_j$ taking the values $-1$ and $1$ with equal probabilities,  and each $Z_j$
standard normal. Put
\begin{equation}\label{3.13}
X_j=\sqrt{1-4^{-j}}\,R_j+2^{-j}Z_j.
\qquad
\end{equation}
Each $X_j$ is centered with variance one, has finite
$\chi^2$ distance from $\mathcal N$, and satisfies
\begin{equation}\label{3.14}
\mathbb E e^{tX_j}\le e^{t^2/2}<e^{t^2}
\qquad(t\ne0,\ j\ge1).
\end{equation}
For every fixed $j$, standardized sums of independent copies of $X_j$
therefore converge in $\chi^2$ distance by
\citet{BCG2019}. This does not give the same conclusion
for the original sequence, whose marginal laws vary with $j$. In fact,
\begin{equation}\label{3.15}
\begin{gathered}
\liminf_{n\to\infty}\chi^2(S_n,\mathcal N)>0.
\end{gathered}
\end{equation}
\end{example}

Proofs of all four examples are given in Section~\ref{SS.5} of the Supplementary Material.

\Needspace{12\baselineskip}
\section{Proofs}\label{S4}
\subsection{Auxiliary results}\label{S4.1}
In this section, we present preliminary material and extract shared technical steps required for the proofs of the main theorems.

The next lemma collects standard analytic facts about the $\chi^2$ distance and Hermite polynomials.  These facts can be found in 
\citet[Propositions~4.1--4.2 and 8.2--8.3]{BCG2019}.  The Identity \eqref{4.4}
is also used in \citet[Lemma~1.3]{Zach2026}. 

\begin{lemma}\label{L1}
If $\chisq{Y}<\infty$, then the moment generating function of $Y$ extends to an entire function, and
\begin{equation}
 \mathbb E e^{tY}\le\sqrt{1+\chisq{Y}}\,e^{t^2}\qquad(t\in\R).\label{4.1}
\end{equation}
If $\mathbb E e^{tY}<\infty$ for every $t\in\mathbb R$, then
\begin{equation}
 e^{-z^2/2}\mathbb E e^{zY}=\sum_{k=0}^\infty\frac{\E H_k(Y)}{k!}z^k,\label{4.2}
\end{equation}
and
\begin{equation}
 \sum_{k=1}^\infty\frac{(\E H_k(Y))^2}{k!}<\infty
       \quad\Longleftrightarrow\quad\chisq{Y}<\infty.\label{4.3}
\end{equation}
If $\chisq{Y}<\infty$, then
\begin{equation}
 \chisq{Y}=\sum_{k=1}^\infty\frac{(\E H_k(Y))^2}{k!}.\label{4.4}
\end{equation}
\end{lemma}

Equation \eqref{4.4} expresses the $\chi^2$ distance
as a Hermite series. To estimate the remainder at each fixed
truncation order, we use a classical Fock space identity that
represents it as a weighted integral over the complex plane.
\begin{lemma}\label{L2}
For an entire function $f(z)=\sum_{k=0}^\infty a_kz^k$, with $dA(z)=du\,dv$ for $z=u+iv$,
one has
\begin{equation}
 \frac1\pi\int_\C|f(z)|^2e^{-|z|^2}\dd A(z)
              =\sum_{k=0}^\infty k!|a_k|^2.\label{4.5}
\end{equation}
For every integer $d\ge0$, put $P_d(z)=\sum_{k=0}^{d}a_kz^k$. Then
\begin{equation}\label{4.6}
	\frac1\pi\int_{\mathbb C}
	|f(z)-P_d(z)|^2e^{-|z|^2}\,dA(z)
	=\sum_{k>d}k!|a_k|^2.
\end{equation}
Identities \eqref{4.5} and \eqref{4.6} hold with values in $[0,+\infty]$.
If the quantities in \eqref{4.5} are finite, then
\begin{equation}
 |f(z)|e^{-|z|^2/2}\to0\quad(|z|\to\infty).\label{4.7}
\end{equation}
For every entire function $f$, one also has
\begin{equation}\label{4.8}
 \int_{\mathbb R}|f(x)|^2e^{-x^2}\,dx
 \le \sqrt{\frac2\pi}\int_{\mathbb C}|f(z)|^2e^{-|z|^2}\,dA(z).
\end{equation}

\end{lemma}
Identity \eqref{4.5} is the case with $p=0$ of
\citet[equation~(3.12)]{Bargmann1967}, and
\eqref{4.6} is its Taylor remainder form.
The decay assertion in \eqref{4.7} follows from
\citet[Theorem~2.10]{Zhu2012Fock}, and 
\eqref{4.8} follows from 
\citet[p.~266]{FabecOlafssonSengupta2006}.

In the proofs of Theorems~\ref{T1} and~\ref{T3},
we estimate the integral in \eqref{4.6}
separately over a disk centered at the origin and over its complement. The proof of Theorem~\ref{T1}
further subdivides the complement. Both proofs use the next lemma
to bound the Taylor remainder inside the disk and the weighted
integral of the Taylor polynomial outside it.
\begin{lemma}\label{L3}
Let $F_1,\ldots,F_n$ be entire functions.
Suppose that, for some $0<h\le1$, $L\ge0$ and $v_j\ge0$,
\[
 |F_j(w)-1|\le v_j|w|^3\quad (|w|\le h),
 \qquad \frac1n\sum_{j=1}^n v_j\le L.
\]
Set
\[
 G_n(z)=\prod_{j=1}^n F_j(z/\sqrt n),\qquad
 P_{n,q}(z)=\sum_{k=0}^{3q}[z^k]G_n(z)\,z^k.
\]
Here $[z^k]f(z)$ denotes the coefficient of $z^k$ in the Taylor series of $f$.
For every fixed integer $q\ge1$, $n\ge2$, and
$
0<\varepsilon\le
\min\left\{\frac h2,\frac1{8(1+L)}\right\},
$
we have
\begin{align}
 \frac1\pi\int_{|z|\le\varepsilon\sqrt n}
 |G_n(z)-P_{n,q}(z)|^2e^{-|z|^2}\,dA(z)
 &\le C(h,L,q)n^{-q-1},\label{4.9}\\
 \frac1\pi\int_{|z|>\varepsilon\sqrt n}
 |P_{n,q}(z)|^2e^{-|z|^2}\,dA(z)
 &\le C(h,L,q)e^{-\varepsilon^2n/2}.\label{4.10}
\end{align}
For every fixed integer $k\ge3$, we have
\begin{equation}\label{4.11}
 |[z^k]G_n(z)|\le C(h,L,k)n^{\lfloor k/3\rfloor-k/2}.
\end{equation}
\end{lemma}

\begin{proof}
Set $g_j(w)=F_j(w)-1$. The function $u_j(w)=g_j(w)/w^3$, with its
value at zero supplied by analytic continuation, satisfies $|u_j(w)|\le v_j$
on $|w|\le h$. For any nonempty subset $I\subseteq\{1,\ldots,n\}$,
Cauchy's coefficient estimate gives
\begin{equation}\label{4.12}
 \left|[w^\ell]\prod_{j\in I}u_j(w)\right|
 \le h^{-\ell}\prod_{j\in I}v_j\qquad(\ell\ge0).
\end{equation}
Write $r=|I|$. For $r\le q$ and $|w|\le h/2$, we obtain
\begin{align}
 &|w|^{3r}\sum_{\ell=3q+1-3r}^{\infty}
 \left|[w^\ell]\prod_{j\in I}u_j(w)\right||w|^\ell\notag\\
 \le{}&|w|^{3r}\prod_{j\in I}v_j
 \sum_{\ell=3q+1-3r}^{\infty}\left(\frac{|w|}{h}\right)^\ell\notag\\
 ={}&\frac{h^{3r-3q-1}|w|^{3q+1}}{1-|w|/h}
 \prod_{j\in I}v_j\notag\\
 \le{}&2h^{3r-3q-1}|w|^{3q+1}\prod_{j\in I}v_j.\label{4.13}
\end{align}
Put $T(w)=\sum_j|g_j(w)|$.
For nonnegative $x_j$,
\begin{equation}\label{4.14}
 \sum_{|I|=r}\prod_{j\in I}x_j
 \le\frac1{r!}\left(\sum_jx_j\right)^r.
\end{equation}
With $x_j=\lvert g_j(w)\rvert$, sum \eqref{4.14}
over $q+1\le r\le n$ to get
\begin{equation}\label{4.15}
\begin{aligned}
 \sum_{r=q+1}^n\sum_{|I|=r}\prod_{j\in I}|g_j(w)|
 \le\sum_{r=q+1}^\infty\frac{T(w)^r}{r!}
 =T(w)^{q+1}\sum_{\ell=0}^\infty\frac{T(w)^\ell}{(q+1+\ell)!}
 \le\frac{T(w)^{q+1}}{(q+1)!}e^{T(w)}.
\end{aligned}
\end{equation}

With $w=z/\sqrt n$,
\[
 G_n(z)
 =1+\sum_{r=1}^{n}\sum_{|I|=r}\prod_{j\in I}g_j(w).
\]
Since $g_j(w)=w^3u_j(w)$, the terms with
$r>q$ have no Taylor coefficients of degree
at most $3q$. Hence
\[
\begin{aligned}
 G_n(z)-P_{n,q}(z)
 ={}&\sum_{r=1}^{\min\{q,n\}}
 \sum_{|I|=r}
 \sum_{\ell=3q+1-3r}^{\infty}
 \left([z^\ell]\prod_{j\in I}u_j(z)\right)w^{3r+\ell}
 &+\sum_{r=q+1}^{n}
 \sum_{|I|=r}\prod_{j\in I}g_j(w).
\end{aligned}
\]
By \eqref{4.14} with $x_j=v_j$ and $\sum_jv_j\le nL$,
\begin{equation}\label{4.16}
  \sum_{|I|=r}\prod_{j\in I}v_j
  \le \frac{(\sum_jv_j)^r}{r!}
  \le \frac{(nL)^r}{r!}.
\end{equation}
For $|z|\le\varepsilon\sqrt n$, we have $|w|\le\varepsilon\le h/2$,
so \eqref{4.13} applies. Summing \eqref{4.13}
over $I$ and using \eqref{4.16} bounds the first sum.
For the second sum, we use \eqref{4.15} with
$T(w)\le |w|^3\sum_jv_j\le nL|w|^3$. Thus
\begin{align*}
 |G_n(z)-P_{n,q}(z)|
 &\le 2\sum_{r=1}^{\min\{q,n\}}
 \frac{(nL)^r}{r!}h^{3r-3q-1}
 \left|\frac z{\sqrt n}\right|^{3q+1}
 +\frac{(L|z|^3/\sqrt n)^{q+1}}{(q+1)!}
 e^{L|z|^3/\sqrt n}\\
 &\le C(h,L,q)n^{-(q+1)/2}
 \bigl(|z|^{3q+1}+|z|^{3q+3}\bigr)e^{|z|^2/8}
 \qquad (|z|\le\varepsilon\sqrt n).
\end{align*}
The last inequality uses $r\le q$, $|z|\le\varepsilon\sqrt n$ and
$L\varepsilon\le1/8$, since
\[
 n^{r-(3q+1)/2}
 \le n^{-(q+1)/2},
 \qquad
 \frac{L|z|^3}{\sqrt n}
 \le L\varepsilon|z|^2\le\frac{|z|^2}{8}.
\]
Squaring and integrating gives
\begin{align*}
 &\frac1\pi\int_{|z|\le\varepsilon\sqrt n}
 |G_n(z)-P_{n,q}(z)|^2e^{-|z|^2}\,dA(z)\\
 \le{}&C(h,L,q)^2n^{-q-1}\frac1\pi\int_{\mathbb C}
 \bigl(|z|^{3q+1}+|z|^{3q+3}\bigr)^2e^{-3|z|^2/4}\,dA(z)\\
 \le{}&C'(h,L,q)n^{-q-1}.
\end{align*}
The last inequality holds because
\begin{equation}\label{4.17}
 \frac1\pi\int_{\mathbb C}|z|^{2m}e^{-\alpha|z|^2}\,dA(z)
 =\int_0^\infty t^me^{-\alpha t}\,dt
 =\frac{m!}{\alpha^{m+1}}
 \qquad(m\ge0,\ \alpha>0).
\end{equation}
This proves \eqref{4.9}.
For each fixed integer $k\ge3$, only subsets $I$ with
$|I|=r$ and $3r\le k$ contribute to $[z^k]G_n$.
Applying \eqref{4.12} with
$\ell=k-3r$, we obtain
\[
 |[z^k]G_n(z)| \le n^{-k/2}\sum_{r=1}^{\min\{n,\lfloor k/3\rfloor\}} \sum_{|I|=r}h^{3r-k}\prod_{j\in I}v_j \le\sum_{r=1}^{\min\{n,\lfloor k/3\rfloor\}} \frac{L^rh^{3r-k}}{r!}n^{r-k/2} \le C(h,L,k)n^{\lfloor k/3\rfloor-k/2}.
\]
Here the second inequality follows from \eqref{4.16},
and the third uses $r\le\lfloor k/3\rfloor$. This proves
\eqref{4.11}.

To prove \eqref{4.10}, note that
\eqref{4.11} bounds the coefficients of degree
at least three in $P_{n,q}$ uniformly in $n$.
Its constant coefficient is one, and its linear and quadratic
coefficients vanish. Thus
$|P_{n,q}(z)|^2\le C(h,L,q)(1+|z|^{6q})$. On the complementary disk,
\[
 e^{-|z|^2}\le e^{-\varepsilon^2n/2}e^{-|z|^2/2}.
\]
Therefore
\[
 \frac1\pi\int_{|z|>\varepsilon\sqrt n} |P_{n,q}(z)|^2e^{-|z|^2}\,dA(z) \le C(h,L,q)e^{-\varepsilon^2n/2} \frac1\pi\int_{\mathbb C}(1+|z|^{6q})e^{-|z|^2/2}\,dA(z) \le C'(h,L,q)e^{-\varepsilon^2n/2}.
\]
By \eqref{4.17}, the integral
is finite, proving \eqref{4.10}.
\end{proof}

The next lemma transfers bounds on the $\chi^2$ distance and
the Hermite remainder from the conditional laws to the unconditional law.
\begin{lemma}\label{L4}
Let $Y$ have conditional laws given a $\sigma$-algebra $\mathcal E$, and suppose
$\mathbb E \chi^2(\mathcal L(Y\mid\mathcal E),\mathcal N)<\infty$.
Then
\begin{equation}\label{4.18}
 \chi^2(Y,\mathcal N)\le\mathbb E \chi^2(\mathcal L(Y\mid\mathcal E),\mathcal N)<\infty,
\end{equation}
and, for every integer $d\ge0$,
\begin{equation}\label{4.19}
 \sum_{k>d}\frac{(\mathbb EH_k(Y))^2}{k!}
 \le\mathbb E\sum_{k>d}
      \frac{[\mathbb E(H_k(Y)\mid\mathcal E)]^2}{k!}.
\end{equation}
\end{lemma}

\begin{proof}
The conditional Gaussian Cauchy--Schwarz inequality gives
\begin{equation}\label{4.20}
 \mathbb E(e^{tY}\mid\mathcal E)
 \le\sqrt{1+\chi^2(\mathcal L(Y\mid\mathcal E),\mathcal N)}\,e^{t^2},
 \qquad t\in\mathbb R.
\end{equation}
Since $\mathbb E\sqrt{1+\chi^2(\mathcal L(Y\mid\mathcal E),\mathcal N)}
 \le 1+\mathbb E \chi^2(\mathcal L(Y\mid\mathcal E),\mathcal N)<\infty$,
taking expectations in \eqref{4.20} yields
\[
 \mathbb E e^{tY}<\infty,\qquad t\in\mathbb R.
\]
Thus all absolute moments are finite, and all
Hermite moments used below are well defined.
By Jensen's inequality, for every integer $k\ge1$,
\begin{equation}\label{4.21}
 \frac{(\mathbb E H_k(Y))^2}{k!}
 =\frac{\{\mathbb E[\mathbb E(H_k(Y)\mid\mathcal E)]\}^2}{k!}
 \le\mathbb E\!\left\{\frac{[\mathbb E(H_k(Y)\mid\mathcal E)]^2}{k!}\right\},
 \qquad k\ge1.
\end{equation}
So we have
\[
\begin{aligned}
 \sum_{k=1}^{\infty}\frac{(\mathbb EH_k(Y))^2}{k!}
 \le\mathbb E\sum_{k=1}^{\infty}
       \frac{[\mathbb E(H_k(Y)\mid\mathcal E)]^2}{k!}
 =\mathbb E \chi^2(\mathcal L(Y\mid\mathcal E),\mathcal N)<\infty.
\end{aligned}
\]
By Lemma~\ref{L1}, this proves \eqref{4.18}.
The bound \eqref{4.19} follows by summing
\eqref{4.21} over $k>d$.
\end{proof}
For $\ell\ge3$, define the conditional cumulant by
\[
\kappa_{\ell,j}(\mathcal E)
=\ell!\,[z^\ell]\log\left(
\sum_{k=0}^{\infty}
\frac{\mathbb E(X_j^k\mid\mathcal E)}{k!}z^k
\right),
\]
where the logarithm is interpreted as a formal power series.

To regroup the terms on the right-hand side of \eqref{4.4}
by powers of $n^{-1}$, we use the following lemma.
\begin{lemma}\label{L5}
For each $n$, let $X_1,\ldots,X_n$ have finite absolute moments of every
order and be independent conditionally on $\mathcal E$, with
\[
\mathbb E(X_j\mid\mathcal E)=0,\qquad
\mathbb E(X_j^2\mid\mathcal E)=1
\quad(1\le j\le n)
\quad\text{almost surely}.
\]
Suppose that, for each fixed $\ell\ge3$,
\[
\left|\frac{1}{n\ell!}\sum_{j=1}^n
\kappa_{\ell,j}(\mathcal E)\right|
\le M_\ell
\qquad\text{almost surely},
\]
where $M_\ell$ is a finite deterministic constant
independent of $n$.

Then, there are deterministic coefficients $c_{k,n}$,
$k\ge1$, given explicitly in Section~\ref{SS.1} of the
Supplementary Material, such that, for every fixed
integer $q\ge1$,
\begin{equation}\label{4.22}
 \left|
 \sum_{d=3}^{3q}\frac{(\mathbb E H_d(S_n))^2}{d!}
 -\sum_{k=1}^{q}\frac{c_{k,n}}{n^k}
 \right|
 \le C(M_3,\ldots,M_{3q},q)n^{-q-1}.
\end{equation}
For each fixed $k$, $|c_{k,n}|\le C(M_3,\ldots,M_{3k},k)$, and these
coefficients do not depend on $q$. The first two coefficients are given by
\begin{equation}\label{4.23}
 c_{1,n}=\frac{1}{6n^2}\left(\sum_{j=1}^n\mathbb E X_j^3\right)^2,\qquad c_{2,n}=\frac{1}{24n^2}\left(\sum_{j=1}^n(\mathbb E X_j^4-3)\right)^2+\frac{5}{36n^4}\left\{\mathbb E\left[\left(\sum_{j=1}^n\mathbb E(X_j^3\mid\mathcal E)\right)^2\right]\right\}^2.
\end{equation}
\end{lemma}

The proof is given in the \hyperref[SS.1]{Supplementary Material}.

\subsection{Proof of Theorem \ref{T1}}\label{S4.2}
For $w=u+iv$, write $M^{(a)}(w)=\mathbb E e^{wY_a}$ and
$G_n(w)=e^{-w^2/2}\mathbb E e^{wS_n}$, and put
\[
 W^{(a)}(w)=e^{-u^2}|M^{(a)}(w)|,\qquad
 W_\pi(w)=\prod_{a=1}^rW^{(a)}(w)^{\pi_a}.
\]
For real $t$, define
\[
 L_n(t)=\sum_{a=1}^rN_a(n)\log M^{(a)}(t)-nt^2,\qquad
 D(t)=\sum_{a=1}^r\pi_a\log M^{(a)}(t)-t^2.
\]
We adopt the convention $0^0=1$.

We first establish that the $\chi^2$ distance is finite for $n\ge m$
and identify the points where $W_\pi=1$ when $D\le0$.

\begin{lemma}\label{L6}
Suppose that the assumptions of Theorem~\ref{T1} hold.
Then $\chi^2(S_n,\mathcal N)<\infty$ for $n\ge m$,
$W_\pi(w)\to0$ as $|w|\to\infty$, and the equation $D(t)=0$ has only finitely many nonzero real solutions. If, in addition, $D\le0$, then
\begin{equation}\label{4.24}
 W_\pi(w)\le1\qquad(w\in\mathbb C),
\end{equation}
and
\begin{equation}\label{4.25}
 \{w\in\mathbb C:W_\pi(w)=1\}
 =\{t\in\mathbb R:D(t)=0\}.
\end{equation}
\end{lemma}

\begin{proof}
By \eqref{2.2},
the functions $M^{(a)}$ are entire and satisfy
$M^{(a)}(t)\le Ce^{t^2}$ for all real $t$, with a common $C\ge1$.
Since the summands are independent, $\mathbb Ee^{tS_n}<\infty$ for every
$t\in\mathbb R$ and $n\ge1$. So Lemmas~\ref{L1}
and~\ref{L2} give the identity
\[
 \frac1\pi\int_{\mathbb C}|G_n(z)|^2e^{-|z|^2}\,\mathrm dA(z)
 =\sum_{k=0}^{\infty}\frac{(\mathbb EH_k(S_n))^2}{k!}
 =1+\chi^2(S_n,\mathcal N),
\]
where the equalities are understood in $[0,+\infty]$.
Factoring the moment generating function of $S_m$, we get
\begin{equation}\label{4.26}
 \prod_a W^{(a)}(w)^{N_a(m)}
 =e^{-m|w|^2/2}|G_m(\sqrt m\,w)|.
\end{equation}
By \eqref{2.3} and the change of variables $z=\sqrt m\,w$, we have
\begin{equation}\label{4.27}
	\frac1\pi\int_{\mathbb C}\prod_aW^{(a)}(w)^{2N_a(m)}\,\mathrm dA(w)
	=\frac1{m\pi}\int_{\mathbb C}|G_m(z)|^2e^{-|z|^2}\,\mathrm dA(z)
	=\frac{1+\chi^2(S_m,\mathcal N)}m<\infty.
\end{equation}
For $w=u+iv$,
\[
W^{(a)}(u+iv)=e^{-u^2}|M^{(a)}(u+iv)|
\le e^{-u^2}M^{(a)}(u)\le C.
\]
Thus for $n\ge m$,
\[
 \prod_aW^{(a)}(w)^{2N_a(n)}
 \le C^{2(n-m)}\prod_aW^{(a)}(w)^{2N_a(m)}.
\]
Applying \eqref{4.26} with $m$ replaced by $n$
and changing variables $z=\sqrt n\,w$, we obtain
\[
 \int_{\mathbb C}|G_n(z)|^2e^{-|z|^2}\,dA(z)<\infty.
\]
So we have 
$\chi^2(S_n,\mathcal N)<\infty$ for $n\ge m$.
Applying \eqref{4.7} to $G_m$
shows that the product on the left-hand side of
\eqref{4.26} tends to zero at infinity.
Set
\begin{equation}\label{4.28}
 \beta=\frac1m\min_{1\le b\le r}\pi_b.
\end{equation}
Since $\beta>0$ and $\pi_a-\beta N_a(m)\ge0$ for $1\le a\le r$, we have
\begin{equation}\label{4.29}
 \begin{aligned}
 W_\pi(w)&=\prod_aW^{(a)}(w)^{\pi_a}\\
 &=\left(\prod_aW^{(a)}(w)^{N_a(m)}\right)^{
       \beta}
   \prod_aW^{(a)}(w)^{
       \pi_a-\beta N_a(m)}\\
 &\le C^{1-m\beta}\left(\prod_aW^{(a)}(w)^{N_a(m)}\right)^\beta
 \longrightarrow0\qquad(|w|\to\infty).
 \end{aligned}
\end{equation}

The mean and variance assumptions yield
\[
 D(t)=-t^2/2+O(t^3)\qquad(t\to0),
\]
whereas \eqref{4.29} gives
$D(t)=\log W_\pi(t)\to-\infty$ as $|t|\to\infty$.
Hence the nonzero roots lie in a compact set separated from zero.
Since $D$ is real analytic,
the expansion at zero shows that 
\begin{equation}\label{4.30}
 \#\{t\in\mathbb R\setminus\{0\}:D(t)=0\}<\infty.
\end{equation}
Under \eqref{2.11}, equivalently $D\le0$, the equality $W_\pi(w)=1$ holds only for real $w$. Indeed, consider the exponential tilt
\citep{Esscher1932,Daniels1954} and its characteristic function
\[
 P_{a,u}(\mathrm dx)=\frac{e^{ux}}{M^{(a)}(u)}\,\mathcal L(Y_a)(\mathrm dx),\qquad
 \phi_{a,u}(v)=\frac{M^{(a)}(u+iv)}{M^{(a)}(u)}.
\]
Write $\mathbb E_{a,u}$ for expectation under $P_{a,u}$.
We have
\[
\begin{aligned}
 W_\pi(u+iv)
 =\left(e^{-u^2}\prod_a M^{(a)}(u)^{\pi_a}\right)
   \prod_a|\phi_{a,u}(v)|^{\pi_a}
 =e^{D(u)}\prod_a|\phi_{a,u}(v)|^{\pi_a}
   \le e^{D(u)}\le1.
\end{aligned}
\]
If $W_\pi(u+iv)=1$, then
$|\phi_{a,u}(v)|=1$ for every $a$.
Since
$\mathbb E_{a,u}|e^{ivY_a}-\phi_{a,u}(v)|^2=1-|\phi_{a,u}(v)|^2$,
each $e^{ivY_a}$ would be constant under $P_{a,u}$ and hence under
the original law $\mathcal L(Y_a)$.
Thus there is a real number $\theta$ such that
$e^{iv\sqrt m S_m}=e^{i\theta}$ almost surely.
If, in addition, $v\ne0$, then
\[
 S_m\in\frac{\theta}{v\sqrt m}+\frac{2\pi}{|v|\sqrt m}\mathbb Z
 \qquad\text{almost surely},
\]
contrary to \eqref{2.3}.
Hence $W_\pi(w)=1$ holds only for real $w$.

\end{proof}

To control the $G_n$ term outside the disk, we use the next lemma to show that the
contribution to the Hermite remainder away from the points where
$W_\pi=1$ is exponentially small. The lemma also gives an
exponential bound for the integral of $e^{2L_n(t)}$ over
$E\cap\mathbb R$.

\begin{lemma}\label{L7}
Suppose that the assumptions of Theorem~\ref{T1} hold.
For every fixed closed set $E\subset\mathbb C$ such that
$\sup_{w\in E}W_\pi(w)<1$, there are $C_E,\lambda_E>0$ such that,
for all sufficiently large $n$,
\begin{equation}\label{4.31}
 \frac1\pi\int_{\sqrt nE}|G_n(z)|^2e^{-|z|^2}\,\mathrm dA(z)
 +\sqrt n\int_{E\cap\mathbb R}e^{2L_n(t)}\,\mathrm dt
 \le C_Ee^{-\lambda_En}.
\end{equation}
\end{lemma}
\begin{proof}
Let $C\ge1$ be a common bound for the functions $W^{(a)}$,
as obtained in the proof of Lemma~\ref{L6}.
Let $E\subset\mathbb C$ be closed with $\sup_E W_\pi<1$.
We may assume $E\ne\varnothing$. Choose $\sup_EW_\pi<\rho<1$.
For the fixed $m$, define
\begin{equation}\label{4.32}
 \pi_{a,n}=\frac{N_a(n)-N_a(m)}{n-m}\qquad(n>m,\ 1\le a\le r).
\end{equation}
Then $\pi_{a,n}\to\pi_a>0$ as $n\to\infty$.
The map
\[
 (p_1,\ldots,p_r,x_1,\ldots,x_r)\longmapsto\prod_ax_a^{p_a}
\]
is uniformly continuous on
$\prod_a[\pi_a/2,1]\times[0,C]^r$, since all
exponents are bounded away from zero. Consequently,
\[
 \sup_{w\in\mathbb C}\left|
 \prod_aW^{(a)}(w)^{\pi_{a,n}}-W_\pi(w)\right|\longrightarrow0.
\]
For all sufficiently large $n$, this gives
\begin{equation}\label{4.33}
 \prod_aW^{(a)}(w)^{2N_a(n)} =\prod_aW^{(a)}(w)^{2N_a(m)} \left(\prod_aW^{(a)}(w)^{\pi_{a,n}}\right)^{2(n-m)} \le\rho^{2(n-m)}\prod_aW^{(a)}(w)^{2N_a(m)},\qquad w\in E.
\end{equation}
The last factor has finite planar integral by
\eqref{4.27}. Its real-axis integral is finite
as well. Indeed, by \eqref{4.26},
\eqref{4.27}, \eqref{4.8},
and the substitution $x=\sqrt m\,t$, we have
\begin{equation}\label{4.34}
 \begin{split}
 \int_{\mathbb R}\prod_aW^{(a)}(t)^{2N_a(m)}\,\mathrm dt
 =\frac1{\sqrt m}\int_{\mathbb R}|G_m(x)|^2e^{-x^2}\,\mathrm dx
 \le\sqrt{\frac{2\pi}{m}}[1+\chi^2(S_m,\mathcal N)]<\infty.
 \end{split}
\end{equation}
Integrating \eqref{4.33} with respect to each
measure yields
\begin{align}
 \frac1\pi\int_{\sqrt nE}|G_n(z)|^2e^{-|z|^2}\,\mathrm dA(z)
 &\le\frac nm[1+\chi^2(S_m,\mathcal N)]\rho^{2(n-m)},\label{4.35}\\
 \sqrt n\int_{E\cap\mathbb R}e^{2L_n(t)}\,\mathrm dt
 &\le\sqrt{\frac{2\pi n}{m}}[1+\chi^2(S_m,\mathcal N)]\rho^{2(n-m)}.\label{4.36}
\end{align}
Absorbing the polynomial factors in \eqref{4.35} and
\eqref{4.36} into the exponential proves
\eqref{4.31}.
\end{proof}

For an integer $q\ge1$ and $\delta>0$, put
\begin{equation}\label{4.37}
 P_{n,q}(z)=\sum_{k=0}^{3q}\frac{\mathbb EH_k(S_n)}{k!}z^k,\qquad \mathcal R_{n,q}=\sum_{k>3q}\frac{(\mathbb EH_k(S_n))^2}{k!},\qquad T_n(\delta)=\sqrt n\int_{|t|>\delta}e^{2L_n(t)}\,\mathrm dt.
\end{equation}

To show that \eqref{2.7} is necessary and
sufficient for \eqref{2.6}, we compare
$\mathcal R_{n,q}$ with $T_n(\delta)$ using the integral in
\eqref{4.6}.

\begin{lemma}\label{L8}
Under the assumptions of Theorem~\ref{T1}, fix an admissible
$\delta>0$ and an integer $q\ge1$.
Then, for all sufficiently large $n$, we have
\begin{equation}\label{4.38}
 T_n(\delta)\le2\sqrt{2\pi}\,\mathcal R_{n,q}+C_qe^{-\lambda_qn},
\end{equation}
and
\begin{equation}\label{4.39}
 \mathcal R_{n,q}\le C_q'[n^{-q-1}+T_n(\delta)]
 \qquad\text{if }D\le0.
\end{equation}
The constants are
independent of $n$ and may depend on the fixed family, $\delta$ and
$q$.
\end{lemma}
\begin{proof}
Throughout the proof, $C_q$ denotes a positive constant, independent
of $n$, that may depend on $q$ and may vary from line to line.
By \eqref{4.2}, centering and variance one give
$e^{-w^2/2}M^{(a)}(w)=1+O(w^3)$ as $w\to0$ for each $a$.
Since the family is finite, there are fixed $0<h\le1$ and
$L<\infty$ such that
\[
 |e^{-w^2/2}M^{(a)}(w)-1|\le L|w|^3
 \qquad(|w|\le h,\ 1\le a\le r).
\]
Lemma~\ref{L3} applies with
$F_j(w)=e^{-w^2/2}\mathbb Ee^{wX_j}$, $v_j=L$ and Taylor polynomial
$P_{n,q}$. For each fixed $k\ge3$, \eqref{4.11} yields
\begin{equation}\label{4.40}
 \mathbb EH_k(S_n)=O\bigl(n^{\lfloor k/3\rfloor-k/2}\bigr).
\end{equation}
For $n\ge m$, Lemma~\ref{L1} and
\eqref{4.6} give
\begin{equation}\label{4.41}
 \begin{split}
 \mathcal R_{n,q}=\frac1\pi\int_{\mathbb C}|G_n(z)-P_{n,q}(z)|^2
                      e^{-|z|^2}\,\mathrm dA(z).
 \end{split}
\end{equation}

For fixed $q$, \eqref{4.40} bounds the coefficients of
$P_{n,q}$, so
\[
 |P_{n,q}(x)|^2\le C_q(1+|x|^{6q}),\qquad \int_{|x|>\delta\sqrt n}|P_{n,q}(x)|^2e^{-x^2}\,\mathrm dx \le C_qe^{-\delta^2n/2}\int_{\mathbb R}(1+|x|^{6q})e^{-x^2/2}\,\mathrm dx \le C_qe^{-\lambda_qn}.
\]
We have
\begin{equation}\label{4.42}
 \begin{aligned}
 T_n(\delta)
 &=\sqrt n\int_{|t|>\delta}|G_n(\sqrt n\,t)|^2e^{-nt^2}\,\mathrm dt
 =\int_{|x|>\delta\sqrt n}|G_n(x)|^2e^{-x^2}\,\mathrm dx\\
 &\le2\int_{\mathbb R}|G_n(x)-P_{n,q}(x)|^2e^{-x^2}\,\mathrm dx
                  +C_qe^{-\lambda_qn}\\
 &\le2\sqrt{2\pi}\,\mathcal R_{n,q}+C_qe^{-\lambda_qn}.
 \end{aligned}
\end{equation}
The first inequality uses $|a+b|^2\le2|a|^2+2|b|^2$. The second follows from
\eqref{4.8} and \eqref{4.41}.
The estimate \eqref{4.42} also holds without independence.
Its left-hand side is then
$\sqrt n\int_{|t|>\delta}e^{-2nt^2}
(\mathbb Ee^{\sqrt n tS_n})^2\,\mathrm dt$.

To prove \eqref{4.39}, assume $D\le0$.
By \eqref{4.30}, choose $B>\delta$ so that every nonzero
real root of $D$ lies in $(-B,B)$.
For $|u|\le B$, $\operatorname{Var}(Y_a)=1$ and $e^{uY_a}>0$ give
\[
 (\log M^{(a)})''(u)
 =\frac{\mathbb E[(Y_a-\mathbb E_{a,u}Y_a)^2e^{uY_a}]}{M^{(a)}(u)}>0.
\]
By finiteness of the family,
\[
 \min_{1\le a\le r}\min_{|u|\le B}(\log M^{(a)})''(u)\ge c>0.
\]
Jensen's inequality gives $M^{(a)}(u)\ge e^{u\mathbb EY_a}=1$.
Using $|x|^4\le4!e^{|x|}$, we get
\[
 \mathbb E_{a,u}|Y_a|^4
 =\frac{\mathbb E[|Y_a|^4e^{uY_a}]}{M^{(a)}(u)}
 \le4!\max_{1\le b\le r}[M^{(b)}(B+1)+M^{(b)}(-B-1)]<\infty.
\]
For independent copies $Y,Y'$ under $P_{a,u}$,
\[
 \mathbb E_{a,u}(Y-Y')^2=2(\log M^{(a)})''(u)\ge2c,
 \qquad
 \mathbb E_{a,u}(Y-Y')^4\le16\mathbb E_{a,u}Y^4\le C.
\]
We obtain
\[
\begin{aligned}
&|\phi_{a,u}(v)|^2
=\mathbb E_{a,u}\cos\bigl(v(Y-Y')\bigr)
\le 1-\frac{v^2}{2}\mathbb E_{a,u}(Y-Y')^2
       +\frac{v^4}{24}\mathbb E_{a,u}(Y-Y')^4\\
\le{}&1-cv^2+Cv^4
\le 1-\frac c2v^2
 \le e^{-cv^2/2}
 \qquad (|u|\le B,\ |v|\le\eta),
\end{aligned}
\]
where $\eta>0$ is chosen with $C\eta^2\le c/2$.
Since $\sum_aN_a(n)=n$, integration gives
\begin{equation}\label{4.43}
 \int_{-\eta}^{\eta}\prod_a
 \left|\frac{M^{(a)}(u+iv)}{M^{(a)}(u)}\right|^{2N_a(n)}\,\mathrm dv
 \le\int_{\mathbb R}e^{-cnv^2/2}\,\mathrm dv
 =\sqrt{\frac{2\pi}{cn}},\qquad |u|\le B.
\end{equation}
Choose
$0<\varepsilon<
\min\{\delta,h/2,1/[8(1+L)]\}$, and put
\[
 U=\{u+iv:\delta<|u|<B,\ |v|<\eta\},\qquad
 V=\mathbb C\setminus(\{|w|<\varepsilon\}\cup U).
\]
By \eqref{4.25}, every equality point is real. The origin lies
in the disk, and every nonzero equality point lies in $U$ by the choices
of $\delta$ and $B$. Hence $W_\pi(w)<1$ on the closed set $V$ by
\eqref{4.24} and \eqref{4.25}.
Continuity and \eqref{4.29} then give
$\sup_VW_\pi<1$, so \eqref{4.35} applies with $E=V$.
We have
\[
 \left|e^{-n(u+iv)^2/2}\right|^2e^{-n(u^2+v^2)}=e^{-2nu^2}.
\]
On $U$, the equality in \eqref{4.44} follows from
Tonelli's theorem and the substitution $z=\sqrt n(u+iv)$.
Applying \eqref{4.43} to bound the inner integral, we have
\begin{equation}\label{4.44}
 \begin{aligned}
 \frac1\pi\int_{\sqrt nU}|G_n(z)|^2e^{-|z|^2}\,\mathrm dA(z)
 &=\frac n\pi\int_{\delta<|u|<B}e^{2L_n(u)}
       \int_{-\eta}^{\eta}\prod_a|\phi_{a,u}(v)|^{2N_a(n)}
                  \,\mathrm dv\,\mathrm du\\
 &\le C\sqrt n\int_{\delta<|u|<B}e^{2L_n(u)}\,\mathrm du
 \le CT_n(\delta).
 \end{aligned}
\end{equation}
The disk $\{|z|<\varepsilon\sqrt n\}$ and the sets $\sqrt nU$,
$\sqrt nV$ cover the plane. Hence
\begin{align*}
 \mathcal R_{n,q}
 &\le\frac1\pi\int_{|z|\le\varepsilon\sqrt n}
       |G_n-P_{n,q}|^2e^{-|z|^2}\,\mathrm dA(z)
 \quad+\frac2\pi\int_{\sqrt nU}|G_n|^2e^{-|z|^2}\,\mathrm dA(z)\\
 &\quad +\frac2\pi\int_{\sqrt nV}|G_n|^2e^{-|z|^2}\,\mathrm dA(z)
 \quad+\frac2\pi\int_{|z|>\varepsilon\sqrt n}
       |P_{n,q}|^2e^{-|z|^2}\,\mathrm dA(z)\\
 &\le C_q[n^{-q-1}+T_n(\delta)+e^{-\lambda_qn}]
 \le C_q'[n^{-q-1}+T_n(\delta)],
\end{align*}
by \eqref{4.9}, \eqref{4.44},
\eqref{4.35} and \eqref{4.10}.
\end{proof}

We now complete the proof of Theorem~\ref{T1}.
By Lemma~\ref{L6}, the distance is finite for
$n\ge m$, and $D$ has only finitely many nonzero real zeros.
If $D(t_0)>0$, the expansion
$D(t)=-t^2/2+O(t^3)$ and continuity force a nonzero root between
zero and $t_0$. Since $\delta$ is admissible, $|t_0|>\delta$.
Choose a fixed closed interval $A\subset\{|t|>\delta\}$ of positive
length on which $D\ge d_0>0$. On $A$,
\[
 \sup_{t\in A}\left|\frac{L_n(t)}n-D(t)\right|
 \le\sum_a\left|\frac{N_a(n)}n-\pi_a\right|
       \sup_{t\in A}|\log M^{(a)}(t)|\longrightarrow0.
\]
Thus $L_n\ge nd_0/2$ on $A$ for large $n$, and
\begin{equation}\label{4.45}
 \int_{|t|>\delta}e^{2L_n(t)}\,\mathrm dt\ge\int_Ae^{2L_n(t)}\,\mathrm dt\ge|A|e^{d_0n}.
\end{equation}

Under the assumptions of the theorem, the expansion
\eqref{2.6} is equivalent to
$\mathcal R_{n,q}=O(n^{-q-1})$. Equation
\eqref{4.38} then gives $T_n(\delta)=O(n^{-q-1})$,
which is \eqref{2.7}.
Conversely, \eqref{2.7} and
\eqref{4.45} imply $D\le0$. Combining
\eqref{2.7} with \eqref{4.39}
then proves \eqref{2.6}.
\qed

\subsection{Proof of Theorem \ref{T2}}\label{S4.3}
For each $1\le\ell\le d$, Theorem~\ref{T1}
shows that the nonzero real solution set of
\eqref{2.15}
is finite.
We can therefore choose a common $\delta$ as specified in
Theorem~\ref{T2}. Put
$p_\ell=\mathbb P(A_\ell)>0$, 
 $p_*=\min_{1\le\ell\le d}p_\ell>0$, and
\begin{equation}\label{4.46}
 B_{n,\ell}(t)=e^{-nt^2}\mathbb E(e^{t\sum_{j=1}^{n}X_j}\mid A_\ell),
 \qquad
 B_n(t)=e^{-nt^2}\mathbb E e^{t\sum_{j=1}^{n}X_j}
       =\sum_{\ell=1}^{d}p_\ell B_{n,\ell}(t).
\end{equation}
For real $t$, we have
\begin{equation}\label{4.47}
 p_*\sum_{\ell=1}^{d}p_\ell B_{n,\ell}(t)^2
 \le B_n(t)^2
 \le\sum_{\ell=1}^{d}p_\ell B_{n,\ell}(t)^2.
\end{equation}
Apply Lemma~\ref{L6} conditional on each $A_\ell$ and take the largest of the
finitely many starting indices. The conditional distances are then
finite. Applying \eqref{4.18} to the
$\sigma$-algebra generated by the partition gives
\begin{equation}\label{4.48}
 \chi^2(S_n,\mathcal N)
 \le\sum_{\ell=1}^{d}p_\ell
       \chi^2(\mathcal L(S_n\mid A_\ell),\mathcal N)<\infty.
\end{equation}
The finitely many conditional type families
on $A_1,\ldots,A_d$ admit common parameters
and constants in Lemma~\ref{L3}; \eqref{4.11} gives,
uniformly in $\ell$,
\begin{equation}\label{4.49}
 \mathbb E(H_k(S_n)\mid A_\ell)
 =O(n^{\lfloor k/3\rfloor-k/2})\qquad(k\ge3\text{ fixed}).
\end{equation}
Retain $G_n$, $P_{n,q}$ and $\mathcal R_{n,q}$ from
Section~\ref{S4.2}, and fixed $q\ge1$.
By \eqref{4.48}, the identity
\eqref{4.41} applies.
After averaging, \eqref{4.49} bounds the coefficients
of $P_{n,q}$ uniformly. Thus \eqref{4.42} applies.
Using $B_n(t)=e^{-nt^2/2}G_n(\sqrt n\,t)$, we get
\begin{equation}\label{4.50}
 \sqrt n\int_{|t|>\delta}B_n(t)^2\,dt
 \le2\sqrt{2\pi}\,\mathcal R_{n,q}+C_qe^{-\lambda_qn}.
\end{equation}
This proves necessity of \eqref{2.17}.

Conversely, by \eqref{4.47},
\eqref{2.17} implies the conditional version of
\eqref{2.7} on each $A_\ell$.
Applying Theorem~\ref{T1} on each $A_\ell$ and then using
\eqref{4.19}, we obtain
\begin{equation}\label{4.51}
 \mathcal R_{n,q}
 \le\sum_{\ell=1}^{d}p_\ell
      \sum_{k>3q}\frac{[\mathbb E(H_k(S_n)\mid A_\ell)]^2}{k!}
 =O(n^{-q-1}).
\end{equation}
This proves sufficiency.

\qed

\subsection{Proof of Theorem \ref{T3}}\label{S4.4}
For an independent collection of centered variables of variance one, write
\[
 v_j=\sqrt{\chi^2(X_j,\mathcal N)},\quad
 F_j(w)=e^{-w^2/2}\mathbb Ee^{wX_j},
\]
and suppose $n^{-1}\sum_jv_j\le a$. Let $G_n$ be as in
Section~\ref{S4.2}. By independence,
$G_n(z)=\prod_{j=1}^n F_j(z/\sqrt n)$.
All $\chi^2(X_j,\mathcal N)$ are finite, so Lemma~\ref{L1} makes each $F_j$ entire. Equations
\eqref{4.2} and \eqref{4.4} give
\begin{equation}\label{4.52}
 F_j(w)=1+\sum_{k=3}^\infty\frac{\mathbb EH_k(X_j)}{k!}w^k,
 \qquad
 \sum_{k=3}^\infty\frac{(\mathbb EH_k(X_j))^2}{k!}=\chi^2(X_j,\mathcal N).
\end{equation}
For all $w\in\mathbb C$, the Cauchy--Schwarz inequality implies
\begin{equation}\label{4.53}
 |F_j(w)-1|
 \le v_j\left(\sum_{k=3}^\infty\frac{|w|^{2k}}{k!}\right)^{1/2}.
\end{equation}
For $\lvert w\rvert\le1$, the series in \eqref{4.53}
is bounded by $e\lvert w\rvert^6/6$, so
\[
 |F_j(w)-1|
 \le\frac{e^{1/2}}{\sqrt6}v_j|w|^3\le v_j|w|^3.
\]
Applying Lemma~\ref{L3} with $h=1$, $L=a$, and
$\varepsilon=1/[8(1+a)]$, we obtain the bounds
\eqref{4.9} and \eqref{4.10}.

For the global estimate, note that for $x\ge0$,
\begin{equation}\label{4.54}
\begin{aligned}
 e^x-1-x-\frac{x^2}{2}
 &\le\frac{16}{15}(e^{x/2}-1)^2,
 \qquad \cosh x-1-\frac{x^2}{2}
 &\le\frac9{16}(e^{x/2}-1)^2.
\end{aligned}
\end{equation}
Equality holds at $x=0$. For $x>0$, see Section~\ref{SS.4}
of the Supplementary Material.

With $x=|w|^2$, the series in \eqref{4.53}
equals $e^x-1-x-x^2/2$. For symmetric laws, the odd Hermite
coefficients vanish, so \eqref{4.53} holds
with the sum restricted to even $k$, in which case the sum
equals $\cosh x-1-x^2/2$. Taking square roots in \eqref{4.54}
and substituting the corresponding bound into
\eqref{4.53}, we obtain
\[
|F_j(w)-1|\le c_0v_j(e^{x/2}-1),
\]
 where $c_0=4/\sqrt{15}$ in general and $c_0=3/4$ when the laws are
 symmetric. Hence, for all $w\in\mathbb C$,
\begin{equation}\label{4.55}
\begin{aligned}
 e^{-x/2}|F_j(w)|
 \le e^{-x/2}\bigl(1+|F_j(w)-1|\bigr)
 \le e^{-x/2}+c_0v_j(1-e^{-x/2}),\qquad x=|w|^2.
\end{aligned}
\end{equation}
Choosing $l$ such that $v_l=\max_{1\le j\le n}v_j$, we obtain
\[
 \sum_{\substack{1\le j\le n\\j\ne l}}v_j
 =\sum_{j=1}^{n}v_j-v_l
 \le\left(1-\frac1n\right)\sum_{j=1}^{n}v_j
 \le(n-1)a.
\]
Since $v_l\le\sum_{j=1}^n v_j\le na$, we have
\[
 \chi^2(X_l,\mathcal N)\le n^2a^2.
\]
The arithmetic--geometric mean inequality applied to
\eqref{4.55} yields, for $|w|\ge\varepsilon$,
\[
 \prod_{j\ne l}e^{-|w|^2/2}|F_j(w)|
 \le\left[c_0a+(1-c_0a)e^{-|w|^2/2}\right]^{n-1}
 \le\rho^{n-1},
 \quad
 \rho=c_0a+(1-c_0a)e^{-\varepsilon^2/2}<1.
\]
Changing variables $z=\sqrt n\,w$ and using
\eqref{4.5} and \eqref{4.52},
\begin{equation}\label{4.56}
 \frac1\pi\int_{|z|>\varepsilon\sqrt n}|G_n(z)|^2e^{-|z|^2}\,dA(z) \le\frac n\pi\rho^{2(n-1)} \int_{\mathbb C}|F_l(w)|^2e^{-|w|^2}\,dA(w) \le n(1+n^2a^2)\rho^{2(n-1)}.
\end{equation}
The moment generating function of $S_n$ is finite on the real line.
By \eqref{4.2}, \eqref{4.5} and
\eqref{4.56},
\[
 \sum_{k=0}^{\infty}\frac{(\mathbb EH_k(S_n))^2}{k!} =\frac1\pi\int_{\mathbb C}|G_n(z)|^2e^{-|z|^2}\,dA(z) \le\varepsilon^2n\max_{|z|\le\varepsilon\sqrt n}|G_n(z)|^2 +n(1+n^2a^2)\rho^{2(n-1)}<\infty.
\]
The maximum is finite by continuity, so
\eqref{4.3} gives $\chi^2(S_n,\mathcal N)<\infty$.
For the present $S_n$, define $P_{n,q}$ and $\mathcal R_{n,q}$
as in \eqref{4.37}.
Using \eqref{4.6}, we split the integral into
the disk and its complement. We apply \eqref{4.9}
inside the disk. Outside the disk, we use
$|G_n-P_{n,q}|^2\le2|G_n|^2+2|P_{n,q}|^2$ together with
\eqref{4.56} for $G_n$ and
\eqref{4.10} for $P_{n,q}$.
The remainder therefore satisfies
\begin{equation}\label{4.57}
 \mathcal R_{n,q} =\frac1\pi\int_{\mathbb C}|G_n-P_{n,q}|^2e^{-|z|^2}\,dA(z) \le C(a,q)n^{-q-1} +2n(1+n^2a^2)\rho^{2(n-1)} +C(a,q)e^{-\varepsilon^2n/2} \le C'(a,q)n^{-q-1}.
\end{equation}
For the last inequality, $\sup_{x\ge1}x^be^{-cx}<\infty$ for every fixed
$b,c>0$.
For $q=1$, combine \eqref{4.57} with
$\lvert\sum_j\mathbb EX_j^3\rvert\le\sqrt6\,na$ to obtain
\begin{equation}\label{4.58}
 \chi^2(S_n,\mathcal N)\le a^2/n+C'(a,1)n^{-2}.
\end{equation}

We now turn to the conditionally independent setting of
Theorem~\ref{T3}.
Condition \eqref{2.18} implies
$\chi^2(\mathcal L(X_j\mid\mathcal E),\mathcal N)\le n^2a^2$.
By \eqref{4.20} with $Y=X_j$,
\[
 \mathbb Ee^{tX_j}
 \le e^{t^2}\sqrt{1+n^2a^2}<\infty\qquad(t\in\mathbb R).
\]
Thus all unconditional moments in the proof are finite.
We apply the independent argument to the conditional product laws.
The conditional versions of \eqref{4.58} and
\eqref{4.57} then hold almost surely with the same
deterministic constants.
In particular,
$\mathbb E\chi^2(\mathcal L(S_n\mid\mathcal E),\mathcal N)<\infty$.
Applying \eqref{4.19} and using the
conditional version of \eqref{4.57}, we have
\begin{equation}\label{4.59}
 \mathcal R_{n,q}
 \le \mathbb E\!\left[
 \sum_{k>3q}\frac{[\mathbb E(H_k(S_n)\mid\mathcal E)]^2}{k!}
 \right]
 \le C'(a,q)n^{-q-1}.
\end{equation}

We now verify the cumulant bounds required by
Lemma~\ref{L5}.
For a variable $Y$ with finite $\ell$th absolute moment, the moment
formula for cumulants and H\"older's inequality give
\begin{equation}\label{4.60}
 |\kappa_\ell(Y)|
 \le\sum_{\mathfrak p}(|\mathfrak p|-1)!
       \prod_{B\in\mathfrak p}\mathbb E|Y|^{|B|}
 \le\sum_{\mathfrak p}(|\mathfrak p|-1)!
       \prod_{B\in\mathfrak p}\bigl(\mathbb E|Y|^\ell\bigr)^{|B|/\ell}
 =\left[\sum_{\mathfrak p}(|\mathfrak p|-1)!\right]\mathbb E|Y|^\ell,
\end{equation}
where $\mathfrak p$ ranges over partitions of $\{1,\ldots,\ell\}$.
The last equality uses $\sum_{B\in\mathfrak p}|B|=\ell$.
For every integer $\ell\ge1$, taking $t=1$ and $t=-1$ in
\eqref{4.20} and using
$|x|^\ell\le\ell!(e^x+e^{-x})$, we have
\begin{equation}\label{4.61}
 \mathbb E(|X_j|^\ell\mid\mathcal E)
 \le 2e\,\ell!\sqrt{1+\chi^2(\mathcal L(X_j\mid\mathcal E),\mathcal N)}.
\end{equation}
Applying \eqref{4.60} and
\eqref{4.61}, we find
\begin{equation}\label{4.62}
\begin{aligned}
 \left|\frac1{n\ell!}\sum_{j=1}^{n}\kappa_{\ell,j}(\mathcal E)\right|
 \le\frac{C_\ell}{n}\sum_{j=1}^{n}\sqrt{1+\chi^2(\mathcal L(X_j\mid\mathcal E),\mathcal N)}
 \le C_\ell(1+a)
 \quad\text{almost surely}.
\end{aligned}
\end{equation}
Thus Lemma~\ref{L5} applies with
$M_\ell=C_\ell(1+a)$. Combining it with \eqref{4.59} yields
\[
 \left|\chi^2(S_n,\mathcal N)
             -\sum_{k=1}^{q}\frac{c_{k,n}}{n^k}\right|
 \le C''(a,q)n^{-q-1},
 \qquad |c_{k,n}|\le C(a,k).
\]
The formulas for $c_{1,n}$ and $c_{2,n}$ in Theorem~\ref{T3} follow directly from \eqref{4.23}.
\qed

\section*{Funding}
Song-Hao Liu was partially supported by the Fundamental Research Funds for
the Central Universities (No. DUT25RC(3)133).

Dawei Lu was supported by the National Natural Science Foundation of China
(No. 12371154) and the National Key R\&D Program of China
(No. 2023YFA1009200).

\section*{Declaration of AI use}
The research ideas and main results of this paper were developed by the authors, who also led the development of the proofs. ChatGPT (OpenAI) assisted in regrouping the Hermite series into an Edgeworth-type expansion in Lemma 5 and contributed substantially to the construction of Example 1. The remaining examples were constructed by the authors, with AI assistance in some calculations. ChatGPT was also used for literature searches and language editing. The authors have verified all contributions from AI and take full responsibility for the entire work.

\AddToHook{cmd/bibsection/after}{\addcontentsline{toc}{section}{\refname}}
\renewcommand{\bibfont}{\normalsize}
\bibliographystyle{cas-model2-names}
\bibliography{bibliography}

\clearpage
\thispagestyle{first}
\shorttitle{Supplementary Material}
\setcounter{section}{0}
\setcounter{subsection}{0}
\setcounter{equation}{0}
\renewcommand{\thesection}{S}
\renewcommand{\theHsection}{supp.\arabic{section}}
\renewcommand{\theHequation}{supp.\arabic{equation}}
\setcounter{lemma}{0}
\renewcommand{\thelemma}{S.\arabic{lemma}}
\providecommand{\theHlemma}{}
\renewcommand{\theHlemma}{supp.\arabic{lemma}}
\setcounter{corollary}{0}
\renewcommand{\thecorollary}{S.\arabic{corollary}}
\providecommand{\theHcorollary}{}
\renewcommand{\theHcorollary}{supp.\arabic{corollary}}

\section{Supplementary Material}\label{SS}
This supplement contains additional proofs and further consequences of Theorem~\ref{T2}. References
without an S prefix refer to the main manuscript.
\subsection{Proof of Lemma~\ref{L5}}\label{SS.1}
\begin{proof}
For the corresponding coefficient formulas in the i.i.d. case, see
\citet[Section~11]{BCG2019}.
Here we first average the conditional Hermite moments and then
regroup their squares in powers of $n^{-1}$.

For $\ell\ge3$, write
\begin{equation}\label{S.1}
 b_{\ell,n}(\mathcal E)
 =\frac1{n\ell!}\sum_{j=1}^{n}\kappa_{\ell,j}(\mathcal E).
\end{equation}
All conditional identities below can be taken outside a single null set, since only
countably many moments and indices occur.
By conditional independence and additivity of conditional cumulants,
the coefficient of $z^\ell$ in the logarithm of the formal
conditional moment series of $S_n$ is
\[
 \frac{n^{-\ell/2}}{\ell!}\sum_{j=1}^{n}\kappa_{\ell,j}(\mathcal E)
 =b_{\ell,n}(\mathcal E)n^{-(\ell-2)/2},\qquad \ell\ge3.
\]
The conditional zero mean and unit variance give coefficients $0$ and $1/2$
at $z$ and $z^2$, respectively. Multiply the conditional moment series by
$e^{-z^2/2}$ and use \eqref{2.1} to write
\begin{equation}\label{S.2}
 \sum_{d=0}^{\infty}
 \frac{\mathbb E(H_d(S_n)\mid\mathcal E)}{d!}z^d
 =\exp\left\{\sum_{\ell=3}^{\infty}
       b_{\ell,n}(\mathcal E)n^{-(\ell-2)/2}z^\ell\right\}.
\end{equation}
Extracting the coefficient of $z^d$ in \eqref{S.2}
gives
\begin{equation}\label{S.3}
\begin{aligned}
 \frac{\mathbb E(H_d(S_n)\mid\mathcal E)}{d!}
 ={}&\sum_{\substack{m_3,\ldots,m_d\ge0\\
                     \sum_{\ell=3}^{d}\ell m_\ell=d}}
 \left(\prod_{\ell=3}^{d}
       \frac{b_{\ell,n}(\mathcal E)^{m_\ell}}{m_\ell!}\right)
 n^{-\frac12\sum_{\ell=3}^{d}(\ell-2)m_\ell},\qquad d\ge3.
\end{aligned}
\end{equation}
For indices with $\sum_{\ell=3}^{d}(\ell-2)m_\ell=s$,
\[
 d=s+2\sum_{\ell=3}^{d}m_\ell,
 \qquad 1\le\sum_{\ell=3}^{d}m_\ell\le s.
\]
For $d\ge3$ and $s\ge1$, define
\begin{equation}\label{S.4}
 a_{d,s,n}
 =\sum_{\substack{m_3,\ldots,m_d\ge0\\
                  \sum_{\ell=3}^{d}\ell m_\ell=d\\
                  \sum_{\ell=3}^{d}(\ell-2)m_\ell=s}}
 \mathbb E\left[
       \prod_{\ell=3}^{d}
          \frac{b_{\ell,n}(\mathcal E)^{m_\ell}}{m_\ell!}
 \right],
\end{equation}
where an empty sum is zero. By \eqref{S.4},
$a_{d,s,n}=0$ unless $s\le d-2$, $d\le3s$, and $d\equiv s\pmod2$.
Taking expectations in \eqref{S.3}
and grouping the terms by $s$, we obtain
\begin{equation}\label{S.5}
 \frac{\mathbb E H_d(S_n)}{d!}
 =\sum_{s=1}^{d-2}a_{d,s,n}n^{-s/2},\qquad d\ge3.
\end{equation}
Since $|b_{\ell,n}(\mathcal E)|\le M_\ell$
almost surely, \eqref{S.4} gives
$|a_{d,s,n}|\le C(M_3,\ldots,M_d,d)$ uniformly in $n$.

Squaring \eqref{S.5} and summing over
$3\le d\le3q$ yields
\[
 \sum_{d=3}^{3q}\frac{(\mathbb E H_d(S_n))^2}{d!}
 =\sum_{d=3}^{3q}d!\sum_{1\le s,t\le d-2}
 a_{d,s,n}a_{d,t,n}n^{-(s+t)/2}.
\]
For every nonzero product,
\[
 s\equiv d\pmod2,\qquad t\equiv d\pmod2,
 \qquad \frac{s+t}{2}\in\mathbb N.
\]
If $s+t=2k$, then
\[
 d\le3\min\{s,t\}\le3k.
\]
Define, for every $k\ge1$,
\begin{equation}\label{S.6}
 c_{k,n}=\sum_{d=3}^{3k}d!
          \sum_{\substack{1\le s,t\le d-2\\s+t=2k}}
                    a_{d,s,n}a_{d,t,n}.
\end{equation}
Thus, for $k\le q$, all contributions to $n^{-k}$ are exactly those
in \eqref{S.6}. After retaining $k\le q$, every remaining
nonzero term has $s+t\ge2q+2$, so their sum has absolute value at most
\[
 n^{-q-1}\sum_{d=3}^{3q}d!
 \sum_{1\le s,t\le d-2}|a_{d,s,n}a_{d,t,n}|
 \le C(M_3,\ldots,M_{3q},q)n^{-q-1}.
\]
This proves \eqref{4.22}. By \eqref{S.6}
and the bounds on $a_{d,s,n}$, we have
$|c_{k,n}|\le C(M_3,\ldots,M_{3k},k)$.

For the first two expansion coefficients, the relevant values from
\eqref{S.4} are
\[
 a_{3,1,n}=\mathbb E b_{3,n},\qquad
 a_{4,2,n}=\mathbb E b_{4,n},\qquad
 a_{6,2,n}=\tfrac12\mathbb E(b_{3,n}^2),
\]
and
\[
 a_{d,1,n}=0\quad(d\ne3),\qquad
 a_{d,2,n}=0\quad(d\notin\{4,6\}),\qquad a_{3,3,n}=0.
\]
Hence the pairs $(s,t)=(1,3)$ and $(3,1)$ contribute nothing to $c_{2,n}$,
and
\[
 c_{1,n}=3!a_{3,1,n}^2,\qquad
 c_{2,n}=4!a_{4,2,n}^2+6!a_{6,2,n}^2.
\]
Substituting \eqref{S.1} and using the conditional mean and variance assumptions gives \eqref{4.23}.
\end{proof}

\subsection{Proofs of Remark \ref{R2} and Corollaries \ref{C1}--\ref{C3}}
\label{SS.2}
Retain $M^{(a)},L_n,D$ and the global tail integral $T_n(\delta)$ from
Section~\ref{S4.2}.

\begin{proof}[Proof of Remark~\ref{R2}]
In the independent setting, take $\mathcal E$ to be trivial. All moments
of each fixed type are finite by \eqref{2.2}. For each $\ell\ge3$,
\[
 |b_{\ell,n}|
 =\left|\frac1{\ell!}\sum_{a=1}^{r}
                      \frac{N_a(n)}n\kappa_\ell(Y_a)\right|
 \le\frac1{\ell!}\max_{1\le a\le r}|\kappa_\ell(Y_a)|=:M_\ell<\infty.
\]
Thus \eqref{4.22} shows that the remainders in
\eqref{2.6} and \eqref{2.8} differ
by $O(n^{-q-1})$, proving their equivalence.
Moreover, \eqref{2.4} gives
\[
 b_{\ell,n}=\frac1{\ell!}\sum_a\frac{N_a(n)}n\kappa_\ell(Y_a)
 \longrightarrow \frac1{\ell!}\sum_a\pi_a\kappa_\ell(Y_a).
\]
By \eqref{S.4} and \eqref{S.6}, it
follows that $c_{k,n}\to c_k$.
\end{proof}

\begin{proof}[Proof of Corollary~\ref{C1}]
For assertion (i), assume \eqref{2.9}.
Then $W_\pi(t)<1$ for every nonzero real $t$.
For any fixed $\delta>0$, continuity and
\eqref{4.29} give
$\sup_{|t|\ge\delta}W_\pi(t)<1$. Apply \eqref{4.36}
with $E=\{t\in\mathbb R:|t|\ge\delta\}$ to obtain
$T_n(\delta)=O(e^{-cn})$. Therefore
\eqref{2.7} holds for every fixed $q$.
Since the summands belong to a fixed finite family,
$\mathbb E H_3(S_n)=O(n^{-1/2})$.
Applying Theorem~\ref{T1} with $q=1$, we conclude that
$\chi^2(S_n,\mathcal N)\to0$.
For assertion (ii), assume $D(t_0)>0$ for some real $t_0$.
By \eqref{4.45},
\eqref{2.7} fails for every fixed $q\ge1$.
For $n\ge m$, \eqref{4.1} applied to $Y=S_n$
and $t=\sqrt n\,t_0$ gives
\[
 1+\chi^2(S_n,\mathcal N)\ge e^{-2nt_0^2}(\mathbb Ee^{t_0\sum_jX_j})^2=e^{2L_n(t_0)}.
\]
Since $L_n(t_0)/n\to D(t_0)>0$, we have
$2L_n(t_0)\ge nD(t_0)$ for all sufficiently large $n$,
proving \eqref{2.10}.
Assertion (iii) of Corollary~\ref{C1} follows from Theorem~\ref{T1} and the
counts in Example~\ref{E1}.
\end{proof}

\begin{proof}[Proof of Corollary~\ref{C2}]
If $D(t_0)>0$ for some $t_0$, the integral in
\eqref{2.12} and the distance both grow at least
exponentially by \eqref{4.45} and \eqref{2.10},
respectively. Thus neither side of
\eqref{2.12} holds.

Suppose $D\le0$. The Taylor expansions of the finitely many type
moment generating functions, the common first two moments, and
$\sum_aN_a(n)=n$ give constants $C_0>0$ and $0<\varepsilon<\delta$ with
\begin{equation}\label{S.7}
 |2L_n(t)+nt^2|\le C_0n|t|^3,
 \qquad 2L_n(t)\le-nt^2/2
 \quad(|t|\le\varepsilon),
\end{equation}
where the second inequality follows by choosing $C_0\varepsilon\le1/2$.
By \eqref{S.7},
\[
 2L_n(u/\sqrt n)\longrightarrow-u^2\qquad(u\text{ fixed}),\qquad 0\le e^{2L_n(u/\sqrt n)}\mathbf1_{\{|u|<\varepsilon\sqrt n\}} \le e^{-u^2/2},\qquad \int_{\mathbb R}e^{-u^2/2}\,du<\infty.
\]
Dominated convergence gives
\begin{equation}\label{S.8}
 \sqrt{\frac n\pi}\int_{-\varepsilon}^{\varepsilon}e^{2L_n(t)}\,dt
 =\frac1{\sqrt\pi}\int_{\mathbb R}e^{2L_n(u/\sqrt n)}
       \mathbf1_{\{|u|<\varepsilon\sqrt n\}}\,du\longrightarrow1.
\end{equation}
The choice of $\delta$ ensures that $D$ has no nonzero zeros
with $|t|\le\delta$. Since $D\le0$, \eqref{4.36}
applies with $E=\{t\in\mathbb R:\varepsilon\le\lvert t\rvert\le\delta\}$, so
\[
\sqrt n\int_{\varepsilon\le|t|\le\delta}
 e^{2L_n(t)}\,dt=O(e^{-c_0n}),
\]
for some $c_0>0$.
Combining \eqref{S.8} with \eqref{4.36}
on $\{\varepsilon\le\lvert t\rvert\le\delta\}$ and using
the definition of $T_n(\delta)$ in \eqref{4.37},
we obtain
\[
\sqrt{\frac n\pi}\int_{\mathbb R}e^{2L_n(t)}\,dt
=1+\frac{T_n(\delta)}{\sqrt\pi}+o(1).
\]
It follows that
\begin{equation}\label{S.9}
\int_{\mathbb R}e^{2L_n(t)}\,dt
\sim\sqrt{\frac\pi n}
\quad\Longleftrightarrow\quad T_n(\delta)\longrightarrow0.
\end{equation}
Taking $q=1$ in \eqref{4.38} and
\eqref{4.39} and using
\eqref{4.11} gives, for some $C,c>0$,
\[
 T_n(\delta)\le2\sqrt{2\pi}\,\chi^2(S_n,\mathcal N)+Ce^{-cn},\qquad
 \chi^2(S_n,\mathcal N)\le C[n^{-1}+n^{-2}+T_n(\delta)].
\]
Consequently,
\begin{equation}\label{S.10}
 \chi^2(S_n,\mathcal N)\to0
 \quad\Longleftrightarrow\quad
 \sqrt n\int_{|t|>\delta}e^{2L_n(t)}\,dt\to0.
\end{equation}
Combining \eqref{S.9}
and \eqref{S.10}
proves \eqref{2.12}.

The left-hand side of \eqref{2.13} excludes $D(t_0)>0$
by \eqref{2.10}, while the integral condition on the right
excludes it by \eqref{4.45}. By definition,
\[
 \int_{|t|>\delta}e^{2L_n(t)}\,dt=O(n^{-\alpha-1/2})
 \quad\Longleftrightarrow\quad T_n(\delta)=O(n^{-\alpha}).
\]
By independence,
\[
 \kappa_k(S_n)=n^{-k/2}\sum_{j=1}^n\kappa_k(X_j).
\]
For trivial $\mathcal E$, \eqref{S.2} reduces to
\begin{equation}\label{S.11}
 1+\sum_{k\ge3}\E H_k(S_n)\frac{z^k}{k!}
 =\exp\left\{\sum_{k\ge3}\kappa_k(S_n)\frac{z^k}{k!}\right\}.
\end{equation}
With trivial $\mathcal E$, \eqref{S.3}
expresses the Hermite moments in terms of the cumulants. To express
the cumulants in terms of the Hermite moments, we take the formal
logarithm of \eqref{S.11} and compare coefficients.
For each fixed $k\ge3$, we obtain
\[
 \frac{\kappa_k(S_n)}{k!}
 =\sum_{\ell=1}^{\lfloor k/3\rfloor}\frac{(-1)^{\ell-1}}\ell
   \sum_{\substack{r_1+\cdots+r_\ell=k\\r_i\ge3}}
   \prod_{i=1}^\ell\frac{\E H_{r_i}(S_n)}{r_i!}.
\]
The sum is finite and every product has at least one factor.

If $\chi^2(S_n,\mathcal N)=O(n^{-\alpha})$, \eqref{4.4} gives
\[
 |\E H_k(S_n)|\le\sqrt{k!\,\chi^2(S_n,\mathcal N)}=O(n^{-\alpha/2}).
\]
Taking a fixed coefficient in the logarithm of
\eqref{S.11} yields $\kappa_k(S_n)=O(n^{-\alpha/2})$.
Also, $T_n(\delta)=O(n^{-\alpha})$ by \eqref{4.42}.
Conversely, assume the two conditions on the right of \eqref{2.13}, and
choose a fixed integer $q\ge1$ with $q+1\ge\alpha$. For $3\le k<\alpha+2$,
the cumulant condition in \eqref{2.13} implies
$\kappa_k(S_n)=O(n^{-\alpha/2})$.
For $\alpha+2\le k\le3q$, the finite family assumption bounds
$\kappa_k(X_j)$ uniformly in $j$. Hence
\[
 |\kappa_k(S_n)|\le C_kn^{1-k/2}\le C_kn^{-\alpha/2}.
\]
Coefficient comparison in \eqref{S.11} therefore gives
$\E H_k(S_n)=O(n^{-\alpha/2})$ for $3\le k\le3q$.
Equation \eqref{4.39} yields
\[
 \chi^2(S_n,\mathcal N)
 \le\sum_{k=3}^{3q}\frac{(\E H_k(S_n))^2}{k!}
 +C_q[n^{-q-1}+T_n(\delta)]=O(n^{-\alpha}).
\]
\end{proof}

\begin{proof}[Proof of Corollary~\ref{C3}]
Under the right-hand condition in \eqref{2.14},
convergence and the stated expansions follow from Theorem~\ref{T1}
and Corollary~\ref{C1}.
Conversely, convergence and \eqref{2.10} imply
\eqref{2.11}. If equality holds at $t_0\ne0$, write
\[
 L_n(t_0)=\sum_a(N_a(n)-n\pi_a)\log M^{(a)}(t_0).
\]
Since the count errors are uniformly bounded, $\lvert L_n(t_0)\rvert\le C$.
For $n\ge m$, Lemma~\ref{L6} gives a density $p_{S_n}$
and finite distance. The Cauchy--Schwarz inequality yields
\[
 |\mathbb Ee^{uS_n}-e^{u^2/2}|
 =\left|\int_{\mathbb R}e^{ux}(p_{S_n}(x)-\varphi(x))\,\mathrm dx\right|
 \le e^{u^2}\sqrt{\chi^2(S_n,\mathcal N)}.
\]
Set $u=\sqrt n\,t_0$. Using $\lvert L_n(t_0)\rvert\le C$, we obtain
\[
 e^{-C}\le e^{L_n(t_0)}
 \le e^{-nt_0^2/2}+\sqrt{\chi^2(S_n,\mathcal N)}\longrightarrow0,
\]
a contradiction.
\end{proof}

\subsection{Further consequences of Theorem \ref{T2}}\label{SS.3}
Throughout this subsection, suppose that the assumptions of
Theorem~\ref{T2} hold, with $\delta$ chosen
as in that theorem.
Retain $A_\ell,p_\ell,p_*,B_n,B_{n,\ell},\mathcal R_{n,q}$
from Section~\ref{S4.3}, and write
$T_{n,\ell}(\delta)=\sqrt n\int_{|t|>\delta}B_{n,\ell}(t)^2\,dt$.
For each $1\le\ell\le d$, let
\[
 m_\ell(t)=\lim_{n\to\infty}\prod_{j=1}^n
       \bigl(\mathbb E(e^{tX_j}\mid A_\ell)\bigr)^{1/n}.
\]

\begin{corollary}\label{CS.1}
Under the assumptions of Theorem~\ref{T2}, the following assertions hold.
\begin{enumerate}[label=(\roman*)]
\item If
\[
 m_\ell(t)<e^{t^2}\qquad(t\ne0,\ 1\le\ell\le d),
\]
then \eqref{2.17} holds for every fixed integer $q\ge1$
(in fact, the left-hand side of \eqref{2.17} decays exponentially).
Consequently, $\chi^2(S_n,\mathcal N)\to0$, and \eqref{2.16}
holds for every fixed integer $q\ge1$. In particular, for all sufficiently large $n$,
\[
 0\le\chi^2(S_n,\mathcal N)-\frac{(\sum_{j=1}^n\mathbb EX_j^3)^2}{6n^3}
 \le\frac{C}{n^2}.
\]

\item If there exist $1\le\ell\le d$ and $t_0\in\mathbb R$ such that
\[
 m_\ell(t_0)>e^{t_0^2},
\]
then \eqref{2.17} fails for every fixed integer $q\ge1$, and
there are $c>0$ and $n_0$ such that
\[
 \chi^2(S_n,\mathcal N)\ge e^{cn}-1\qquad(n\ge n_0).
\]
\end{enumerate}
\end{corollary}

\begin{proof}
For (i), apply Corollary~\ref{C1}(i) on each $A_\ell$.
The upper bound in \eqref{4.47} gives exponential
decay of the integral in \eqref{2.17}.
The unconditional distance tends to zero by \eqref{4.48}.
By Theorem~\ref{T2}, \eqref{2.16} holds
for every fixed integer $q\ge1$.
Conditional independence and the conditional zero means give
$\mathbb E H_3(S_n)=n^{-3/2}\sum_{j=1}^n\mathbb E X_j^3$.
The lower bound in (i) follows from \eqref{4.4}, and
the upper bound follows from \eqref{2.16} with $q=1$.

For (ii), Corollary~\ref{C1}(ii) on $A_\ell$ and
Remark~\ref{R3} show that \eqref{2.17} fails
for every fixed integer $q\ge1$. Applying \eqref{4.1} with
$Y=S_n$ and $t=\sqrt n\,t_0$, and using \eqref{4.46}, we obtain
\[
 1+\chi^2(S_n,\mathcal N)
 \ge B_n(t_0)^2
 \ge p_\ell^2 B_{n,\ell}(t_0)^2
 \ge e^{cn}
\]
for some $c>0$ and all sufficiently large $n$, since
$B_{n,\ell}(t_0)^{1/n}\to e^{-t_0^2}m_\ell(t_0)>1$.
\end{proof}

In the critical case, $m_\ell(t)\le e^{t^2}$ for all $t$ and all
$\ell$, with equality at some nonzero $t$ on at least one atom.
By Theorem~\ref{T2}, for each fixed integer $q\ge1$,
the expansion \eqref{2.16} holds exactly when
\eqref{2.17} holds.

The unconditional limiting product can be expressed in terms of the
$m_\ell$:
\begin{equation}\label{S.12}
 \lim_{n\to\infty}
 \left(\mathbb Ee^{t\sum_{j=1}^nX_j}\right)^{1/n}
 =\max_{1\le\ell\le d}m_\ell(t),\qquad t\in\mathbb R.
\end{equation}
Indeed, by \eqref{4.46},
\[
 p_*^{1/n}\max_{1\le\ell\le d}B_{n,\ell}(t)^{1/n}
 \le B_n(t)^{1/n}
 \le\max_{1\le\ell\le d}B_{n,\ell}(t)^{1/n}.
\]
Since $p_*^{1/n}\to1$ and $B_{n,\ell}(t)^{1/n}\to e^{-t^2}m_\ell(t)$,
multiplying the limit by $e^{t^2}$ gives \eqref{S.12}.

\begin{corollary}\label{CS.2}
Under the assumptions of Theorem~\ref{T2},
\begin{align}\label{S.13}
 \chi^2(S_n,\mathcal N)\longrightarrow0
 &\quad\Longleftrightarrow\quad
 \int_{\mathbb R}B_n(t)^2\,dt\sim\sqrt{\frac{\pi}{n}}\notag\\
 &\quad\Longleftrightarrow\quad
 \sqrt n\int_{|t|>\delta}B_n(t)^2\,dt\longrightarrow0\notag\\
 &\quad\Longleftrightarrow\quad
 \chi^2(\mathcal L(S_n\mid A_\ell),\mathcal N)\longrightarrow0
 \quad(1\le\ell\le d).
\end{align}
Moreover, for every fixed $\alpha>0$ and any admissible $\delta$,
\begin{equation}\label{S.14}
 \chi^2(S_n,\mathcal N)=O(n^{-\alpha})
 \quad\Longleftrightarrow\quad
 \begin{cases}
 \displaystyle\int_{|t|>\delta}B_n(t)^2\,dt=O(n^{-\alpha-1/2}),\\[2mm]
 \mathbb EH_k(S_n)=O(n^{-\alpha/2}).
 \end{cases}
\end{equation}
The second condition is required for every integer $k$ satisfying
$3\le k<3\alpha$ and is empty when $0<\alpha\le1$.
\end{corollary}

\begin{proof}
By \eqref{4.50} with $q=1$ and
$\mathcal R_{n,1}\le\chi^2(S_n,\mathcal N)$, convergence of the
unconditional distance implies
$\sqrt n\int_{|t|>\delta}B_n(t)^2\,dt\to0$.
By \eqref{4.47}, this integral condition implies
$T_{n,\ell}(\delta)\to0$ on every atom. Consequently,
\eqref{4.45} rules out $m_\ell(t)>e^{t^2}$ on any atom.
Applying \eqref{S.10} to the conditional law
on each $A_\ell$, we conclude that
$\chi^2(\mathcal L(S_n\mid A_\ell),\mathcal N)\to0$ for every $\ell$.
Equation~\eqref{4.48} gives unconditional convergence.

To relate the full integral in \eqref{S.13} to the tail
condition, we apply \eqref{S.7} on each $A_\ell$.
For a common $0<\eta<\delta$, we have
\[
 B_{n,\ell}(u/\sqrt n)\longrightarrow e^{-u^2/2},\qquad
 B_{n,\ell}(u/\sqrt n)^2\mathbf1_{\{|u|<\eta\sqrt n\}}
 \le e^{-u^2/2}.
\]
The same convergence and domination hold for the mixture by
\eqref{4.46} and \eqref{4.47}.
Dominated convergence after the substitution $u=\sqrt n\,t$ gives
\[
 \sqrt{\frac n\pi}\int_{|t|<\eta}B_n(t)^2\,dt\longrightarrow1.
\]
Suppose $\chi^2(\mathcal L(S_n\mid A_\ell),\mathcal N)\to0$ for every $\ell$.
Applying \eqref{S.10} on each $A_\ell$
with the admissible cutoff $\eta<\delta$ and using the upper bound in
\eqref{4.47}, we obtain
$\sqrt n\int_{|t|>\eta}B_n(t)^2\,dt\to0$. Adding the integrals over
$|t|<\eta$ and $|t|>\eta$ proves the full integral asymptotic in
\eqref{S.13}.

Conversely, suppose the full integral asymptotic in
\eqref{S.13} holds. Subtracting the integral over
$|t|<\eta$ from the full integral and using $\eta<\delta$, we obtain
\[
 \sqrt n\int_{|t|>\delta}B_n(t)^2\,dt
 \le\sqrt n\int_{|t|\ge\eta}B_n(t)^2\,dt\longrightarrow0.
\]
This proves \eqref{S.13}.

For \eqref{S.14}, necessity follows from
\eqref{4.50} with $q=1$ and
\eqref{4.4}. Conversely, suppose the conditions on
the right of \eqref{S.14} hold and choose a fixed
integer $q\ge1$ with $q+1\ge\alpha$.
By \eqref{4.47} and \eqref{4.45},
the tail condition in \eqref{S.14} implies
$m_\ell(t)\le e^{t^2}$ for every $\ell$ and $t$.
We first use \eqref{4.19} and apply
\eqref{4.39} to each conditional remainder.
The lower bound in \eqref{4.47}
then controls the sum of the conditional tail integrals, giving
\begin{equation}\label{S.15}
 \mathcal R_{n,q} \le\sum_{\ell=1}^{d}p_\ell C_{q,\ell} \left[n^{-q-1}+\sqrt n\int_{|t|>\delta}B_{n,\ell}(t)^2\,dt\right] \le C_q\left[n^{-q-1}+\sqrt n\int_{|t|>\delta}B_n(t)^2\,dt\right] =O(n^{-\alpha}).
\end{equation}
Here $p_*^{-1}$ is absorbed into the constant.
For each fixed integer $k\ge3\alpha$ with $k\ge3$,
\eqref{4.49} gives
\[
 |\mathbb EH_k(S_n)|^2
 =O(n^{2\lfloor k/3\rfloor-k})=O(n^{-\alpha}),
 \qquad k-2\lfloor k/3\rfloor\ge k/3\ge\alpha.
\]
For $3\le k<3\alpha$, the coefficient condition in
\eqref{S.14} gives
$|\mathbb EH_k(S_n)|^2=O(n^{-\alpha})$.
By \eqref{4.4}, summing the finitely many terms of
degrees $3$ through $3q$ and adding \eqref{S.15}
proves sufficiency.
\end{proof}

\begin{corollary}\label{CS.3}
Suppose that the assumptions of Theorem~\ref{T2}
hold. On each $A_\ell$, let $r_\ell$ be the number of types,
$N_{a,\ell}(n)$ the count of type $a$ among the first $n$ terms,
and $\pi_{a,\ell}$ its limiting frequency. Suppose in addition that
\[
 \sup_{1\le\ell\le d,\ 1\le a\le r_\ell,\ n\ge1}
 |N_{a,\ell}(n)-n\pi_{a,\ell}|<\infty.
\]
Then
\[
 \chi^2(S_n,\mathcal N)\longrightarrow0
 \quad\Longleftrightarrow\quad
 m_\ell(t)<e^{t^2}\qquad(t\ne0,\ 1\le\ell\le d).
\]
Furthermore, under the assumptions of this corollary, either
condition implies \eqref{2.16} for every fixed integer $q\ge1$.
\end{corollary}

\begin{proof}
Corollary~\ref{C3} on each $A_\ell$ makes
$\chi^2(\mathcal L(S_n\mid A_\ell),\mathcal N)\to0$ equivalent
to $m_\ell(t)<e^{t^2}$ for all $t\ne0$. Equation
\eqref{S.13} then gives the equivalence for the
unconditional distance. The expansion follows from
Corollary~\ref{CS.1}(i).
\end{proof}

\subsection{Proof of \texorpdfstring{\eqref{4.54}}{(\ref{4.54})}}\label{SS.4}
\begin{proof}
Absolute convergence of the exponential series permits subtraction term by term:
\begin{equation}\label{S.16}
 (e^{x/2}-1)^2-\frac{15}{16}\left(e^x-1-x-\frac{x^2}{2}\right) =\frac{x^2[(x^2-60)^2+60(x-6)^2]}{23040} +\sum_{k=7}^\infty\left(\frac1{16}-2^{1-k}\right)\frac{x^k}{k!}\ge0.
\end{equation}
Equation~\eqref{S.16} proves the first inequality in
\eqref{4.54}.

For the second inequality in \eqref{4.54} with $x>0$, substitute
$t=e^{-x/2}\in(0,1)$ to obtain
\[
 \frac{\cosh x-1-x^2/2}{(e^{x/2}-1)^2}
       =\frac{(1+t)^2}{2}-\frac{2t^2(\log t)^2}{(1-t)^2}.
\]
The function $-\log t-2(1-t)/(1+t)$ vanishes at $1$ and has derivative
\[
 -\frac1t+\frac4{(1+t)^2}
              =-\frac{(1-t)^2}{t(1+t)^2}\le0.
\]
Thus $-\log t\ge2(1-t)/(1+t)$, and the preceding ratio is at most
$(1+t)^2/2-8t^2/(1+t)^2$. Finally,
\[
 \frac9{16}-\left[\frac{(1+t)^2}{2}-\frac{8t^2}{(1+t)^2}\right]
 =\frac{(7t-1)^2+8t^2(1-t)(5+t)}{16(1+t)^2}\ge0.\qedhere
\]
\end{proof}

\subsection{Proofs of the examples}\label{SS.5}
\begin{lemma}\label{LS.1}
Write $p_{s,a}(x)=(2\pi s)^{-1/2}\exp(-(x-a)^2/(2s))$.
Every finite mixture of Gaussian laws with variances in $(0,2)$ has
finite $\chi^2$ distance. If $v,w>0$ and $v+w-vw>0$, then
\begin{equation}
 \int_\R\frac{p_{v,0}(x)p_{w,0}(x)}{\varphi(x)}\dd x
                        =(v+w-vw)^{-1/2}.\label{S.17}
\end{equation}
\end{lemma}
\begin{proof}
For $0<s<2$, the quadratic coefficient in the exponent of
$p_{s,a}(x)^2/\varphi(x)$ is $-(2-s)/(2s)<0$, so the integral is finite.
Convexity of $\chi^2$ in its first argument establishes the assertion for
finite mixtures.
For \eqref{S.17}, the quadratic coefficient in the exponent
is $-(v+w-vw)/(2vw)<0$, and Gaussian integration gives the stated value.
\end{proof}

\begin{proof}[Proof of Example~\ref{E1}]
The equalities $\E\xi^2=1$ and $\E\xi^4=100$ yield
\begin{equation}\label{S.18}
 \E Y=0,\quad\E Y^2=1,\quad\E Y^3=0,
 \quad\E Y^4=\frac{109}{4}.
\end{equation}
Independence gives
\begin{equation}\label{S.19}
  M_Y(t):=\mathbb E e^{tY}
  =e^{t^2/4}
    \left(\frac{99}{100}
          +\frac{1}{100}\cosh(\sqrt{50}\,t)\right).
\end{equation}
Lemma~\ref{LS.1} ensures finite $\chi^2$ distance for
the three-component Gaussian mixture $Y$, whose component variance is $1/2$.
Also,
\begin{equation}\label{S.20}
 e^{-t^2}M_Y(t)\le \exp\left(-\frac34t^2+\sqrt{50}|t|\right).
\end{equation}
At $t=\sqrt2$,
\begin{equation}
 M_Y(\sqrt2)>e^2.\label{S.21}
\end{equation}

For $x>0$, define
\[
 \ell_0(x)=\log\frac{99+\cosh x}{100},\qquad
 g(x)=\frac{\ell_0(x)}{x^2},\qquad
 H_*(x)=x\ell_0'(x)-2\ell_0(x).
\]
We have
\[
 g'(x)=\frac{H_*(x)}{x^3},\qquad
 H_*''(x)=\frac{x\sinh x\,(9799-99\cosh x)}{(99+\cosh x)^3}.
\]
By continuous extension, $H_*(0)=H_*'(0)=0$. The sign of $H_*''$
changes from positive to negative at $\operatorname{arcosh}(9799/99)$.
Since $\ell_0'(x)\to1$ and $\ell_0''(x)=O(e^{-x})$, we have
$H_*'(x)=x\ell_0''(x)-\ell_0'(x)\to-1$ as $x\to\infty$. Thus $H_*$
first increases from zero and then decreases to $-\infty$. Its unique
positive zero is the point $x_*$ in Example~\ref{E1}, with
$H_*'(x_*)<0$. Thus $g$ attains its unique maximum at $x_*$ and
\begin{equation}
 g'(x_*)=0,\qquad g''(x_*)=\frac{H_*'(x_*)}{x_*^3}<0.\label{S.22}
\end{equation}

By \eqref{S.19} and the unique maximum of $g$ at $x_*$,
\begin{equation}\label{S.23}
 \log M_Y(t)-\frac{t^2}{2}
 \le\frac{B_0}{t_*^2}t^2,\qquad t\ne0.
\end{equation}
Equality holds if and only if $t=\pm t_*$. By \eqref{S.21} and \eqref{S.23},
$B_0/t_*^2>1/2$. Thus $B_0>0$ and $0<\pi_*=t_*^2/(2B_0)<1$.
For every real $t$,
\begin{equation}\label{S.24}
 D(t)=\pi_*\left(\log M_Y(t)-\frac{t^2}{2}\right)-\frac{t^2}{2}\le0.
\end{equation}
By \eqref{S.23} and $\pi_*=t_*^2/(2B_0)$, equality in \eqref{S.24} holds
exactly at $t=0,\pm t_*$. Equations~\eqref{S.24},
\eqref{S.22}, and \eqref{S.19} give
\[
 D''(\pm t_*)<0.
\]

For $K=0$, set $N_Y(0)=0$ and $N_Y(n)=\lfloor\pi_*n\rfloor$ for $n\ge1$.
The increments of $N_Y(n)=\lfloor\pi_*n\rfloor$ belong to $\{0,1\}$,
with first increment zero. Choose
type $Y$ for an increment of one and the standard normal law otherwise.

For fixed $K\ne0$, let $f(x)=\pi_*x-K\log x$. Since both $f'(x)$ and
$f(x)/x$ tend to $\pi_*\in(0,1)$, choose an integer $N$ such that
$0<f'(x)<1$ for $x\ge N$ and $1\le\lfloor f(N)\rfloor\le N-1$. Place
exactly $\lfloor f(N)\rfloor$ variables of type $Y$ among the first $N$
terms, keeping the first term normal. For $n>N$, the increments of
$\lfloor f(n)\rfloor$ belong to $\{0,1\}$ and determine the types as
before. This realizes \eqref{3.3}.

In both constructions, take the variables to be independent.
Equations \eqref{S.18} and \eqref{S.20}
verify \eqref{1.1} and \eqref{2.2}, and the first normal
summand satisfies \eqref{2.3} with $m=1$. In both cases
$N_Y(n)/n\to\pi_*$ and $N_Z(n)/n\to1-\pi_*$. These limits verify
\eqref{2.4} and yield, for every real $t$,
\[
  \prod_{j=1}^n(\mathbb E e^{tX_j})^{1/n}
  =M_Y(t)^{N_Y(n)/n}e^{N_Z(n)t^2/(2n)}
  \longrightarrow M_Y(t)^{\pi_*}e^{(1-\pi_*)t^2/2}.
\]
Together with \eqref{S.24}, this proves \eqref{3.2},
with equality exactly at $t=0,\pm t_*$.

We evaluate the global tail integral for the counts in
\eqref{3.3}. Put $B(t)=\log M_Y(t)-t^2/2$. For all
sufficiently large $n$,
\[
 L_n(t)=nD(t)+(-K\log n+\epsilon_n)B(t),\qquad |\epsilon_n|\le1.
\]
For every $n$, \eqref{S.19} and the standard normal moment
generating function $e^{t^2/2}$ imply
\[
 L_n(t)\le-\frac n2t^2+n\sqrt{50}|t| \le-\frac n4t^2\;(|t|\ge4\sqrt{50}),\quad \sqrt n\int_{|t|>4\sqrt{50}}e^{2L_n(t)}\,dt \le\sqrt n\int_{|t|>4\sqrt{50}}e^{-nt^2/2}\,dt =O(e^{-c_0 n}),
\]
for some $c_0>0$. Since $L_n(t)/n\to D(t)$, the pointwise bound gives
$D(t)\le-t^2/4<0$ for $|t|\ge4\sqrt{50}$. Hence $t_*<4\sqrt{50}$.

At $\tau\in\{-t_*,t_*\}$ we have $B(\tau)=B_0$ and
$D(\tau)=D'(\tau)=0$, $D''(\tau)<0$. Choose fixed, disjoint small open
intervals $I_\tau$ around these two points, contained in $\{\delta<|t|<4\sqrt{50}\}$.
For $\tau+s\in I_\tau$,
\[
 -Cs^2\le D(\tau+s)\le-cs^2,\qquad B(\tau+s)=B_0+O(|s|).
\]
The constants here and below may depend on the fixed $K$, but not on $n$.
Consequently,
\[
 -Cn s^2-C(1+\log n)|s|-C
 \le L_n(\tau+s)+KB_0\log n
 \le-cn s^2+C(1+\log n)|s|+C.
\]
Using $C(1+\log n)|s|\le(c/2)ns^2+C'(1+\log n)^2/n$, we obtain
\[
 \int_{I_\tau}e^{2L_n(t)}\,dt
 \le e^{2C}n^{-2KB_0}\exp\{2C'(1+\log n)^2/n\}
            \int_{\mathbb R}e^{-cn s^2}\,ds
 \le C_+n^{-2KB_0-1/2},
\]
for some $C_+>0$. For all sufficiently large $n$,
$[\tau-n^{-1/2},\tau+n^{-1/2}]\subset I_\tau$. For $|s|\le n^{-1/2}$,
$L_n(\tau+s)+KB_0\log n\ge-C[2+(1+\log n)/\sqrt n]\ge-C_-$ for some
$C_->0$. Hence
\[
 \int_{I_\tau}e^{2L_n(t)}\,dt
 \ge n^{-2KB_0}e^{-2C_-}\int_{-n^{-1/2}}^{n^{-1/2}}ds
 =2e^{-2C_-}n^{-2KB_0-1/2}.
\]

The compact set
$\{\delta\le |t|\le4\sqrt{50}\}\setminus(I_{-t_*}\cup I_{t_*})$
contains none of the equality points $0,\pm t_*$ in
\eqref{S.24}. By continuity, the supremum of $D$
over this set is strictly negative, giving the first bound below. The second follows from the identity
$L_n(t)-nD(t)=(-K\log n+\epsilon_n)B(t)$ with $|\epsilon_n|\le1$ and
the boundedness of $B$ on $\{\delta\le |t|\le4\sqrt{50}\}$.
After decreasing $c$ and enlarging $C$ if necessary, we have,
for all sufficiently large $n$,
\[
\begin{gathered}
 \sup_{\substack{\delta\le|t|\le4\sqrt{50}\\t\notin\bigcup_\tau I_\tau}}D(t)\le-c,
 \qquad
 \sup_{\delta\le|t|\le4\sqrt{50}}|L_n(t)-nD(t)|\le C\log n,\\
 \sqrt n\int_{\substack{\delta<|t|\le4\sqrt{50}\\t\notin\bigcup_\tau I_\tau}}
 e^{2L_n(t)}\,dt
 \le C\sqrt n\,e^{-2cn+2C\log n}=O(e^{-cn}).
\end{gathered}
\]
Combining the bounds on the three regions gives
\begin{equation}\label{S.25}
 T_n(\delta)=\sqrt n\int_{|t|>\delta}e^{2L_n(t)}\,dt
                 \asymp n^{-2KB_0}.
\end{equation}

For every fixed integer $q\ge1$, \eqref{S.25}
yields \eqref{2.7} if and only if
$2KB_0\ge q+1$. Theorem~\ref{T1}
therefore proves \eqref{3.5}.

Since all third moments vanish, taking $q=1$ in
\eqref{4.38} and \eqref{4.39}
and using \eqref{S.25} gives, for some
$c_1,C_1,\lambda>0$,
\[
 c_1n^{-2KB_0}-C_1e^{-\lambda n}
       \le\chisq{S_n}\le C_1n^{-2}+C_1n^{-2KB_0}.
\]
Since $e^{-\lambda n}n^{2KB_0}\to0$, the lower bound is eventually
at least $(c_1/2)n^{-2KB_0}$. Independence, centering and unit variances give
\[
 \mathbb E H_4(S_n)
 =\mathbb E S_n^4-3
 =\frac{1}{n^2}\sum_{j=1}^n(\mathbb E X_j^4-3)
 =\frac{97N_Y(n)}{4n^2}.
\]
Consequently, \eqref{4.4} yields
\[
 \chisq{S_n}
 \ge\frac{(\mathbb E H_4(S_n))^2}{4!}
 =\frac1{24}\left(\frac{97N_Y(n)}{4n^2}\right)^2
 \ge c'n^{-2}
\]
for all sufficiently large $n$, since $N_Y(n)/n\to\pi_*>0$. The maximum of these two lower bounds is at least a fixed positive multiple of their sum. This proves \eqref{3.6}.

\end{proof}

Consider an independent sequence with the same two types as in
Example~\ref{E1}, satisfying \eqref{2.3}, and suppose
the limiting frequency of $Y$ is $\varpi\in(0,1)$.
If $0<\varpi<\pi_*$, then \eqref{S.23} yields
\[
 \log\left[e^{-t^2}M_Y(t)^\varpi(e^{t^2/2})^{1-\varpi}\right]
       \le-\frac12\left(1-\frac\varpi{\pi_*}\right)t^2<0\quad(t\ne0).
\]
Thus \eqref{2.9} holds. Corollary~\ref{C1}(i) gives
\eqref{2.7} for every fixed $q\ge1$, so
Theorem~\ref{T1} yields \eqref{2.6}.
If, instead, $\pi_*<\varpi<1$, the same logarithm equals
$(\varpi-\pi_*)B_0>0$ at $t_*$, and \eqref{2.10} gives
exponential growth.

\begin{proof}[Proof of Example~\ref{E2}]
For $0\le r<1$, let $Y_r$ have law
$\tfrac12N(0,1-r)+\tfrac12N(0,1+r)$.
By \eqref{S.17},
\begin{equation}\label{S.26}
\chi^2(Y_r,\mathcal N)
=\frac12\left[(1-r^2)^{-1/2}+(1+r^2)^{-1/2}\right]-1.
\end{equation}
This expression is zero at $r=0$, tends to infinity as $r\to1^-$, and
has derivative $\frac r2[(1-r^2)^{-3/2}-(1+r^2)^{-3/2}]>0$
for $0<r<1$.
Thus every $r_k$ exists and is unique; moreover $r_k\ge r_1>0$.
All the independent variables are symmetric, have variance
one and finite marginal $\chi^2$ distances. For $n\ge2$, choose
$K\ge1$ with $2^K\le n<2^{K+1}$. Then
\[
\Delta_n=\frac{2^{K+1}-2}{4n}<\frac12,\qquad
\delta_n\ge\frac{4^K}{16n}>\frac n{64}.
\]
This proves \eqref{3.7}. Theorem~\ref{T3}
applies with the trivial sigma-algebra and $a=1/2$.
The defining equation for $r_k$ and $(1+r_k^2)^{-1/2}\le1$ imply
$(1-r_k^2)^{-1/2}\ge4^k/8$, hence $0<1-r_k^2\le64\,16^{-k}$. Thus
\begin{equation}\label{S.27}
 \sum_{k=1}^K r_k^2=K+O(1)\sim\frac{\log n}{\log2}.
\end{equation}

For \eqref{3.8}, direct substitution gives
$\chi^2(p_{j,u},\mathcal N)=u^2\chi^2(q_j,\mathcal N)$.
The density $p_{j,u}$ is symmetric and has variance one, so
$\mathbb E(\widetilde X_j\mid U=u)=0$ and
$\mathbb E(\widetilde X_j^2\mid U=u)=1$
for every $j\ge1$ and $u\in[0,1]$. By \eqref{3.7}, the value $u\Delta_n$ of the left-hand side
of \eqref{2.18} at $U=u$ satisfies $u\Delta_n\le\Delta_n<1/2$.

At a special index,
$\mathbb E(\widetilde X_{2^k}^4\mid U)=3+3Ur_k^2$.
The Gaussian moment generating functions and conditional independence yield
\[
 e^{-z^2/2}\mathbb E(e^{z\widetilde S_n}\mid U=u)
 =\prod_{k=1}^K
 \left[1+u\left(\cosh\left(\frac{r_kz^2}{2n}\right)-1\right)\right].
\]
For $u=1$, this is the corresponding function for $S_n$.
Only powers divisible by four occur. Comparing coefficients gives
\[
 \mathbb E(H_4(\widetilde S_n)\mid U=u)
 =\frac{3u}{n^2}\sum_{k=1}^K r_k^2.
\]
At degree eight, one degree-eight term or two degree-four terms
contribute. Each contribution is $O(n^{-4})$ uniformly for $u\in[0,1]$,
since $r_k<1$. There are $K+\binom K2$ such contributions, so
$\mathbb E(H_8(\widetilde S_n)\mid U=u)=O(K^2n^{-4})$.
Averaging the fourth coefficient produces
$\mathbb EH_4(\widetilde S_n)=3(2n^2)^{-1}\sum_{k=1}^K r_k^2$.
The uniform eighth-coefficient bound applies both at $u=1$ and after
averaging over $U$. In both cases its squared contribution is
$O(K^4n^{-8})=O(n^{-4})$.
Applying \eqref{4.59} with $q=3$ therefore yields
\[
 \begin{aligned}
 \chi^2(S_n,\mathcal N)
 &=\frac{3}{8n^4}\left(\sum_{k=1}^K r_k^2\right)^2+O(n^{-4})
 \sim\frac{3}{8(\log2)^2}\frac{(\log n)^2}{n^4},\\
 \chi^2(\widetilde S_n,\mathcal N)
 &=\frac{3}{32n^4}\left(\sum_{k=1}^K r_k^2\right)^2+O(n^{-4})
 \sim\frac{3}{32(\log2)^2}\frac{(\log n)^2}{n^4}.
 \end{aligned}
\]
Here the asymptotics follow from \eqref{S.27}
and $n^{-4}=o((\log n)^2/n^4)$.
This proves the independent asymptotic and \eqref{3.9}.
By conditional independence and $\operatorname{Var}(U)=1/12$,
\[
\operatorname{Cov}(\widetilde X_{2^k}^4,\widetilde X_{2^\ell}^4)
=9r_k^2r_\ell^2\operatorname{Var}(U)
=\frac34r_k^2r_\ell^2>0
\quad(k\ne\ell).
\]

It remains to rule out conditional independence given a fixed finite
partition. Define
\[
V_k=\frac{\widetilde X_{2^k}^4-3}{3r_k^2},
\qquad A_m=\frac1m\sum_{k=1}^m V_k.
\]
We have $\mathbb E(V_k\mid U)=U$. Every conditional Gaussian component
has variance at most two, so
$\mathbb E(\widetilde X_{2^k}^8\mid U)\le105\cdot2^4$.
Together with $r_k\ge r_1>0$, this implies
$\sup_k\mathbb E V_k^2<\infty$. For any $\sigma$-algebra $\mathcal G$
given which the $V_k$ are conditionally independent, we have
\begin{equation}\label{S.28}
 \mathbb E\left|A_m-\mathbb E(A_m\mid\mathcal G)\right|^2
 =\frac1{m^2}\sum_{k=1}^m\mathbb E\operatorname{Var}(V_k\mid\mathcal G)
 \le\frac Cm.
\end{equation}
By \eqref{S.28} with $\mathcal G=\sigma(U)$
and $\mathbb E(V_k\mid U)=U$, we have $A_m\to U$ in $L^2$. Suppose the
same infinite sequence were conditionally independent given a
$\sigma$-algebra $\mathcal F$ generated by a fixed finite partition.
Then the $V_k$ would be conditionally independent given $\mathcal F$,
so \eqref{S.28} applies with
$\mathcal G=\mathcal F$. By the $L^2$ contraction property of
conditional expectation,
\[
 \|U-\mathbb E(U\mid\mathcal F)\|_2\le 2\|U-A_m\|_2+\|A_m-\mathbb E(A_m\mid\mathcal F)\|_2\longrightarrow0.
\]
Thus $U=\mathbb E(U\mid\mathcal F)$ almost surely. A real random variable measurable with respect to a finite
partition has finite support, contradicting the uniform distribution of
$U$ on $[0,1]$.
\end{proof}

\begin{proof}[Proof of Example~\ref{E3}]
The law of $Y$ gives $\mathbb EY=0$ and $Y^2=\sqrt2Y+1$. Iterating the
recurrence yields
\begin{equation}\label{S.29}
(\mathbb E Y^k)_{k=1}^6=(0,1,\sqrt2,3,4\sqrt2,11).
\end{equation}
For $f(t)=\log\mathbb E e^{tY}$, $f''(t)$ is the variance under the
exponential tilt of $Y$. Centering the second moment at the midpoint
of $[-b,a]$ gives $f''(t)\le(a+b)^2/4=3/2$. Since $f(0)=f'(0)=0$, we have
$\mathbb E e^{\pm tY}\le e^{3t^2/4}$ for all $t\in\mathbb R$.

The four atoms of $\mathcal E=\sigma(R,T)$ have positive probabilities.
On each atom, the independence of the $Y_j$ and $Z_j$ and the construction
\eqref{3.10} give independent variables with a
period-four pattern of laws in $\{\N,\mathcal L(Y),\mathcal L(-Y)\}$.
If only one of $Y,-Y$ occurs, its frequency and the normal
frequency are both $1/2$. Otherwise, the frequencies are
$1/2,1/4,1/4$. In both cases, \eqref{2.4} holds. Equation \eqref{S.29}
gives the mean and variance in \eqref{1.1} for $Y$ and $-Y$,
and $S_1^{(i)}=Z_1$ verifies \eqref{2.3} with $m=1$.
The bounds $\mathbb E e^{\pm tY}\le e^{3t^2/4}$ and
$\mathbb E e^{tZ_1}=e^{t^2/2}$ give \eqref{2.2} and, on each atom,
\[
\mathbb E\left[e^{t\sum_{j=1}^nX_j^{(i)}}\mid\mathcal E\right]
\le \exp\left\{\left(\frac{n-m_n}{2}+\frac{3m_n}{4}\right)t^2\right\}
\le e^{5nt^2/8}.
\]
Taking $n$th roots gives an upper bound of $e^{5t^2/8}<e^{t^2}$ for the
limit in \eqref{2.15} when $t\ne0$.
Averaging the conditional moment generating functions and substituting
in \eqref{2.17}, we bound its left-hand side by
$\int_{|t|>\delta}e^{-3nt^2/4}\,dt=O(e^{-c_\delta n})$ for any fixed
$\delta>0$. Thus \eqref{2.17} holds for each fixed integer
$q\ge1$. By Theorem~\ref{T2},
\eqref{2.16} and \eqref{4.4} yield
\begin{equation}\label{S.30}
0\le\chi^2(S_n^{(i)},\N)
-\sum_{h=3}^{3q}\frac{(\mathbb EH_h(S_n^{(i)}))^2}{h!}
\le C_{\theta,q}n^{-q-1},\qquad i=0,1,2,
\end{equation}
for all sufficiently large $n$.

Write $\ell_n=\lfloor m_n/2\rfloor$, $d_n=m_n-2\ell_n\in\{0,1\}$ and
$F(w)=e^{-w^2/2}\mathbb E e^{wY}$. By \eqref{S.29},
\begin{equation}\label{S.31}
F(w)=1+\frac{\sqrt2}{6}w^3
 -\frac{\sqrt2}{20}w^5-\frac1{180}w^6+O(w^7).
\end{equation}
Let $\varepsilon_j^{(i)}$ be the sign in
$X_{2j}^{(i)}=\varepsilon_j^{(i)}Y_j$, and set
$D_n^{(i)}=\sum_{j=1}^{m_n}\varepsilon_j^{(i)}$.
By \eqref{3.10},
\[
D_n^{(0)}=(\ell_n+d_n)R-\ell_nT,\qquad
D_n^{(1)}=(\ell_n+d_n)R+\ell_nT,\qquad
D_n^{(2)}=d_nR.
\]
The conditional generating function
$e^{-z^2/2}\mathbb E[e^{zS_n^{(i)}}\mid\mathcal E]$ is
$\prod_{j=1}^{m_n}F(\varepsilon_j^{(i)}z/\sqrt n)$.
Using \eqref{4.2} and \eqref{S.31} to extract
its coefficients and then averaging over $\mathcal E$, we obtain
\begin{equation}\label{S.32}
\mathbb EH_3(S_n^{(i)})
 =\frac{\sqrt2\,\mathbb ED_n^{(i)}}{n^{3/2}},\qquad
\mathbb EH_4(S_n^{(i)})=0,\qquad
\mathbb EH_5(S_n^{(i)})
 =-\frac{6\sqrt2\,\mathbb ED_n^{(i)}}{n^{5/2}}.
\end{equation}
For degree six, the individual sixth-degree terms in
\eqref{S.31} contribute $-4m_n/n^3$ to the Hermite moment.
The pairs of cubic terms contribute
$40\,\mathbb E\sum_{1\le j<k\le m_n}\varepsilon_j^{(i)}\varepsilon_k^{(i)}/n^3$.
Since $2\sum_{1\le j<k\le m_n}\varepsilon_j^{(i)}\varepsilon_k^{(i)}=(D_n^{(i)})^2-m_n$,
\begin{equation}\label{S.33}
\mathbb EH_6(S_n^{(i)})
 =\frac{20\,\mathbb E[(D_n^{(i)})^2]-24m_n}{n^3}.
\end{equation}
By \eqref{S.29},
$\sum_{j=1}^n\mathbb E[(X_j^{(i)})^3\mid\mathcal E]=\sqrt2D_n^{(i)}$.
Given $R,T$, the cubes at indices $2$ and
$6$ are independent and both have mean $\sqrt2R$, so their unconditional
covariance is $\operatorname{Var}(\sqrt2R)=2(1-\theta^2)$.
The marginal laws for $i=1,2$ coincide by \eqref{3.10}
and $T\overset d=-R$.

For $i=0$, $\mathbb ED_n^{(0)}=\theta m_n$.
By \eqref{S.32} and \eqref{S.30}
with $q=1$,
\[
\chi^2(S_n^{(0)},\N)
=\frac{\theta^2m_n^2}{3n^3}+O(n^{-2})
\sim\frac{\theta^2}{12n},
\]
since $m_n/n\to1/2$.
For $i=1$, $\mathbb ED_n^{(1)}=\theta d_n$. Using
$\mathbb E(RT)=-\theta^2$, we find
\[
\mathbb E[(D_n^{(1)})^2]
=\frac{1-\theta^2}{2}m_n^2+\frac{1+\theta^2}{2}d_n^2.
\]
Equations \eqref{S.32} and \eqref{S.33}
give a total contribution of $O(n^{-3})$ from degrees three to five
and $\mathbb EH_6(S_n^{(1)})\sim5(1-\theta^2)/(2n)$. Thus
\eqref{S.30} with $q=2$ yields
\[
\chi^2(S_n^{(1)},\N)
=\frac{(\mathbb EH_6(S_n^{(1)}))^2}{6!}+O(n^{-3})
\sim\frac{5(1-\theta^2)^2}{576n^2}.
\]
This proves both assertions in \eqref{3.11}.

For $i=2$, define $Q(w)=F(w)F(-w)$ and
$B_\theta(w)=\frac{1+\theta}{2}F(w)+\frac{1-\theta}{2}F(-w)$.
By \eqref{3.10}, each pair consists of
$F(Rz/\sqrt n)$ and $F(-Rz/\sqrt n)$. Multiplying the paired factors
and averaging the unpaired factor $F(Rz/\sqrt n)$ when $d_n=1$, we obtain
\begin{equation}\label{S.34}
e^{-z^2/2}\mathbb E e^{zS_n^{(2)}}
=Q(z/\sqrt n)^{\ell_n}B_\theta(z/\sqrt n)^{d_n}.
\end{equation}
The even analytic function $Q$ has no terms of degree two or four by
\eqref{S.31}, so $Q(w)=1+O(w^6)$. In
\eqref{S.34}, the coefficient of $z^h$ involves
at most one factor of $Q-1$ for $7\le h\le11$ and at most two for $h=12$.
Since $\ell_n=O(n)$ and $d_n\in\{0,1\}$, \eqref{4.2} gives
$\mathbb EH_h(S_n^{(2)})=O(n^{1-h/2})$ for $7\le h\le11$ and
$\mathbb EH_{12}(S_n^{(2)})=O(n^{-4})$. The terms of degrees seven
through twelve in \eqref{S.30} therefore sum to
$O(n^{-5})$. The fifth-degree term is also $O(n^{-5})$ by
\eqref{S.32} with $D_n^{(2)}=d_nR$.
Substituting \eqref{S.32} and \eqref{S.33}
into \eqref{S.30} with $q=4$ gives
\begin{equation}\label{S.35}
0\le\chi^2(S_n^{(2)},\N)
-\frac{\theta^2d_n^2}{3n^3}
-\frac{(20d_n^2-24m_n)^2}{720n^6}
\le C_\theta n^{-5}.
\end{equation}
Setting $d_n=0$ for even $m_n$ and $d_n=1$ for odd $m_n$ in
\eqref{S.35}, we obtain the two cases of
\eqref{3.12},
\[
 \chi^2(S_n^{(2)},\N) =\frac{4m_n^2}{5n^6}+O(n^{-5})\sim\frac1{5n^4}, \quad m_n\ \text{even},\qquad \chi^2(S_n^{(2)},\N) =\frac{\theta^2}{3n^3}+O(n^{-4}), \quad m_n\ \text{odd}.
\]

By \eqref{3.10}, for every $\sigma$-algebra
$\mathcal F$ the conditional law of each $X_{2j}^{(i)}$ is supported on
$\{a,-a,b,-b\}$ almost surely. The conditional $\chi^2$ distances to
$\N$ are therefore infinite, so \eqref{2.18} in
Theorem~\ref{T3} fails for every $n\ge2$.
\end{proof}

\begin{lemma}\label{LS.2}
For every real random variable $Y$ and every $t\in\R$,
\begin{equation}
 |\E e^{itY}-e^{-t^2/2}|^2\le\chisq{Y}.\label{S.36}
\end{equation}
\end{lemma}
\begin{proof}
When $\chisq{Y}<\infty$, the Cauchy--Schwarz inequality gives
\[
 |\E e^{itY}-e^{-t^2/2}|^2
 =\left|\int e^{itx}\left(\frac{p_Y(x)}{\varphi(x)}-1\right)\varphi(x)\dd x\right|^2
 \le\chisq{Y}.
\]
The case $\chisq{Y}=+\infty$ requires no estimate.
\end{proof}

\begin{proof}[Proof of Example~\ref{E4}]
Each marginal is centered with variance one and has a positive smooth
density; its two Gaussian components have variance $4^{-j}<2$, so
Lemma~\ref{LS.1} gives finite $\chi^2$ distance.
The series comparison $(2k)!\ge2^kk!$ yields $\cosh x\le e^{x^2/2}$, hence
\[
 \mathbb E e^{tX_j}=\cosh\bigl(\sqrt{1-4^{-j}}\,t\bigr)e^{4^{-j}t^2/2}
                                    \le e^{t^2/2}.
\]
This verifies both conditions of \eqref{1.3} for each fixed marginal.

Conditionally on $R_1,\ldots,R_n$, $S_n$ is Gaussian with variance
$n^{-1}\sum_{j=1}^n4^{-j}\in(0,1/4]$, so Lemma~\ref{LS.1} implies
$\chisq{S_n}<\infty$.

It remains to show that convergence in $\chi^2$ distance fails.
\begin{equation}
 |\E e^{i\pi\sqrt n\,S_n}|
 =\prod_{j=1}^n e^{-\pi^24^{-j}/2}
             \left|\cos\bigl(\pi\sqrt{1-4^{-j}}\bigr)\right|.\label{S.37}
\end{equation}
Every factor is in $(0,1]$. Since
$0<1-\sqrt{1-4^{-j}}=4^{-j}/(1+\sqrt{1-4^{-j}})\le4^{-j}$,
\[
 0\le1-e^{-\pi^24^{-j}/2}\left|\cos\bigl(\pi\sqrt{1-4^{-j}}\bigr)\right|
                   \le\frac{\pi^2}{2}(4^{-j}+16^{-j}).
\]
The right-hand side is summable. The factors are eventually at least $1/2$, and $\log x\ge-2(1-x)$ for $1/2\le x\le1$ shows that the tail sum of their logarithms is finite. Thus \eqref{S.37} tends to a positive constant $b_*$.
Applying \eqref{S.36} with $Y=S_n$ and
$t=\pi\sqrt n$ and using the reverse triangle inequality, we obtain
\begin{equation}\label{S.38}
 \liminf_n\chisq{S_n}\ge b_*^2>0,
\end{equation}
since $e^{-\pi^2n/2}\to0$.
\end{proof}

\end{document}